\documentclass[12pt,reqno]{amsart}
\usepackage{amssymb}
\usepackage{amsmath}
\usepackage{amscd,amsxtra,amsthm}
\usepackage[all]{xy}
\usepackage{pictex}
\usepackage{graphicx}
\usepackage{mathtools}
\usepackage{float}
\usepackage{xcolor}
\usepackage[utf8]{inputenc}
\usepackage[T1]{fontenc}
\usepackage{subcaption}
\usepackage{tikz}
\usepackage{tkz-tab}
\usepackage{caption}
\usepackage{todonotes}

\usepackage{hyperref}
\hypersetup{colorlinks, citecolor=blue}
\usepackage{mathtools}
\usepackage{multirow}

\usepackage{comment}

\newtheorem{lemma}{Lemma}[section]

\newtheorem{theorem}[lemma]{Theorem}

\theoremstyle{definition}

\theoremstyle{remark}

\numberwithin{equation}{section}

\begin{document}

\title[Chromatic Gallai-Ramsey Numbers Involving Stars]{$\mathbf{3}$-Color $\mathbf{(1,2)}$-Chromatic Gallai-Ramsey Numbers Involving Stars}

\author{Mark Budden}
\address{Department of Mathematics and Computer Science, Western Carolina University, Cullowhee, NC, USA.}
\email{mrbudden@email.wcu.edu}

\author{Prashreet Poudel}
\address{Department of Mathematics and Computer Science, Western Carolina University, Cullowhee, NC, USA.}
\email{ppoudel1@catamount.wcu.edu}


\begin{abstract} In his 1980 dissertation, Michael Jaccobson considered chromatic Ramsey numbers of the form $$r^3_{1,2}(K_3, K_3, K_3, K_{1,i}, K_{1,j}, K_{1,k}),$$ defined to be the least $n\in \mathbb{N}$ such that every $3$-coloring of $K_n$ (using red, blue, and green) contains a monochromatic $K_3$, a red/blue $K_{1,i}$, a red/green $K_{1,j}$, or a blue/green $K_{1,k}$.  In this paper, we describe the evaluation of an analogue of these chromatic Ramsey numbers for Gallai colorings (i.e., those that avoid rainbow triangles). The main tool used in our proofs is a structure theorem for Gallai colorings, which is a reinterpretation of a 1967 result of Gallai.
\end{abstract}

\maketitle

%%%%%%%%%%%%%%%%%%%%%%%%%%%%%%%%%%%%%%%%%%%%%%%%%
% Introduction
%%%%%%%%%%%%%%%%%%%%%%%%%%%%%%%%%%%%%%%%%%%%%%%%%
\section{Introduction}\label{intro}

A {\it $t$-coloring} of a complete graph $K_n$ is a function $$f:E(K_n)\longrightarrow \{1, 2, \dots , t\}$$ defined on the edge set of $K_n$.  
A {\it Gallai $t$-coloring} of $K_n$ is a $t$-coloring $f$ that satisfies $$|\{f(xy), f(xz), f(yz)\}|\le 2,$$ for all pairwise distinct $x,y,z\in V(K_n)$.  Such colorings are named in honor of Tibor Gallai (see \cite{Gallai}), whose work on transitively orientable graphs resulted in a theorem equivalent to the following structure theorem for such colorings.  This theorem is a useful tool in the determination of Ramsey numbers for Gallai colorings, and will it will provide the main proof technique showcased in this paper.

\begin{theorem}[\cite{GS}]\label{Gallaistruct} Every Gallai colored complete graph can be formed by taking a $2$-colored complete graph of order at least $2$, and replacing each of its vertices with Gallai colored complete graphs.
\end{theorem}

In the statement of Theorem \ref{Gallaistruct}, the $2$-colored complete graph of order at least $2$ is called the {\it base graph}.  The Gallai colored complete graphs that replace the vertices in the base graph are called the {\it blocks}.  The partition of the vertex set of $K_n$ into the vertex sets of the blocks is called a {\it Gallai partition} of $V(K_n)$.  Along with Theorem \ref{Gallaistruct}, the following lemma will simplify some of our work (see Lemma 3.1 of \cite{MN}).

\begin{lemma}[\cite{MN}]\label{not3}
If $\mathcal{B}$ is the base graph for a Gallai partition, chosen to have minimal order, then $|V(\mathcal{B})|\ne 3$.
\end{lemma}

When $f$ is a Gallai $3$-coloring of $K_n$, we refer to the colors $1$, $2$, and $3$, as red, blue, and green, respectively.  If $x$ is a vertex in $K_n$, then the {\it red neighborhood of $x$} is defined by $$N_r(x):=\{y\in V(K_n) \ | \ f(xy) \ \mbox{is red} \}.$$  The {\it blue neighborhood} $N_b(x)$ and the {\it green neighborhood} $N_g(x)$ are defined analogously.  %The {\it red degree of $x$} is defined by ${\rm deg}_r(x):=|N_r(x)|$, and we define ${\rm deg}_b(x)$ and ${\rm deg}_g(x)$ similarly.  Note that $${\rm deg}_r(x)+{\rm deg}_b(x)+{\rm deg}_g(x)=n-1.$$

The {\it $3$-color $(1,2)$-chromatic Gallai-Ramsey number} $$gr^3_{1,2}(G_r, G_b, G_g, G_{rb}, G_{rg}, G_{bg})$$ is defined to be the least $n\in \mathbb{N}$ such that every Gallai $3$-coloring of $K_n$ contains a red $G_r$, a blue $G_b$, a green $G_g$, a red/blue $G_{rb}$, a red/green $G_{rg}$, or a blue/green $G_{bg}$.  A {\it critical coloring} for $$gr^3_{1,2}(G_r, G_b, G_g, G_{rb}, G_{rg}, G_{bg})$$ is a Gallai $3$-coloring of $K_{gr^3_{1,2}(G_r, G_b, G_g, G_{rb}, G_{rg}, G_{bg})-1}$ that avoids a red $G_r$, a blue $G_b$, 
a green $G_g$, a red/blue $G_{rb}$, a red/green $G_{rg}$, and a blue/green $G_{bg}$. 
The numbers $$gr^3_{1,2}(G_r, G_b, G_g, G_{rb}, G_{rg}, G_{bg})$$ were first considered in the non-Gallai setting by Liu and Chung in \cite{LC} in 1977.  Jacobson \cite{J1} extended Liu and Chung's work in 1980 to the case where $G_r$, $G_b$, and $G_g$ are all isomorphic to $K_3$ and $G_{rb}$, $G_{rg}$, and $G_{bg}$ are stars (see also Section 2.3.2 of \cite{B2}).  In this paper, we consider such numbers for Gallai colorings.

For $2\le i\le j\le k$, we will prove that {\small $$gr^3_{1,2}(K_3, K_3, K_3, K_{1,i}, K_{1,j}, K_{1,k})=\begin{dcases} 3 & \mbox{if \quad $i=2=j$ and $k\ge 2$,} \\ 
4 & \mbox{if \quad $i\in \{2, 3\}$ and $j=3=k$,} \\
5 & \mbox{if }\begin{dcases} \mbox{$i=2$, $j\ge 3$, and $k\ge 4$,} \\ 
	\mbox{$i=3$, $j\in \{3,4\}$, and $k=4$, or} \\ 
	\mbox{$i=4=j=k$,} \end{dcases} \\
6 & \mbox{if }\begin{dcases} \mbox{$i=3$, $j\in \{3,4\}$, and $k\ge 5$,} \\ 
	\mbox{$i=3$ and $j=5=k$, or} \\
	\mbox{$i,j\in\{4,5\}$ and $k=5$,} \end{dcases} \\
7 & \mbox{if }\begin{dcases} \mbox{$i=3$, $j\ge 5$, and $k\ge 6$,} \\
	\mbox{$i=4$, $j\in \{4,5\}$, and $k\ge 6$,} \\
	\mbox{$i=4$ and $j=6=k$, or} \\
	\mbox{$i,j\in \{5,6\}$ and $k=6$,}\end{dcases} \\
8 & \mbox{if \quad  $i=5=j$ and $k\ge 7$,} \\
9 & \mbox{if }\begin{dcases} \mbox{$i=4$, $j\ge 6$, and $k\ge 7$,} \\
	\mbox{$i=5$, $j=6$, and $k\ge7$,} \\
	\mbox{$i=5$ and $j=7=k$,} \\
	\mbox{$i=6=j$ and $k\in \{7,8\}$, or} \\
	\mbox{$i\in \{6,7\}$ and $j=7=k$,}\end{dcases}\\
10 & \mbox{if }\begin{dcases} \mbox{$i=5$, $j=7$, and $k\ge 8$ or} \\
	\mbox{$i\in \{6,7\}$, $j=7$, and $k=8$, } \end{dcases} \\
11 & \mbox{if }\begin{dcases} \mbox{$i\in \{5,6\}$, $j\ge 8$, and $k\ge 8$,}\\
	\mbox{$i=6$, $j\ge 6$, and $k\ge 9$,} \\
	\mbox{$i=7$, $j\ge 7$, and $k\ge 9$, or} \\
	\mbox{$i\ge 7$, $j\ge 8$, and $k\ge 8$.}\end{dcases} 
\end{dcases}$$}
Our proof of this result is broken up into separate theorems, based on the value of $i$.

\section{Main Results}\label{main}

In this section, we completely evaluate $$gr^3_{1,2}(K_3, K_3, K_3, K_{1,i}, K_{1,j}, K_{1,k}),$$ for $i,j,k\ge 2$.   In order to avoid some redundancy in our arguments, we begin by proving two simple lemmas concerning the existence of monochromatic triangles in Gallai colorings.

\begin{lemma}\label{not5inB2}
Let $f$ be a Gallai $3$-coloring of $K_n$ with base graph $\mathcal{B}$ such that
$|V(\mathcal{B})| = 2$.  If either block has order at least $5$, then there exists a
monochromatic $K_3$.
\end{lemma}

\begin{proof}
Without loss of generality, assume the edge in $\mathcal{B}$ is red. If
either block contains a red edge, then that edge, along with a single vertex from the other block, forms a red $K_3$.  So, assume that each block only contains blue and green edges.  Since $r(K_3, K_3) = 6$ \cite{GG}, if either block has order at least $6$, then there exists a monochromatic $K_3$.
\end{proof}

\begin{lemma}\label{not3inblock4/5}
Let $f$ be a Gallai $3$-coloring of $K_n$ with base graph $\mathcal{B}$ chosen to have minimal order.  If $|V(\mathcal{B})| \in {4,5}$ and any block has order at least $3$, then there exists a monochromatic $K_3$.
\end{lemma}

\begin{proof}
Suppose that $|V(\mathcal{B})| \in \{4, 5\}$ and assume that the edges in $\mathcal{B}$ are red and blue.  By the minimality of $\mathcal{B}$, each vertex in $\mathcal{B}$ is incident with both red and blue edges.   This is due to the fact that if a vertex $x$ in $\mathcal{B}$ is only incident with edges in one color, then a base graph with only two vertices can be formed with one block corresponding with $x$ and the other block corresponding with the other vertices in $\mathcal{B}$.
If any block contains a red or a blue edge, then that edge, along with a single vertex from another block that joins to it with the same color, forms a monochromatic $K_3$.  So, assume that all edges contained in the blocks are green.   Then if any block has order at least $3$, it will contain a green $K_3$.
\end{proof}

With Lemmas \ref{not5inB2} and \ref{not3inblock4/5} in place, we now begin the evaluation of $$gr^3_{1,2}(K_3, K_3, K_3, K_{1,i}, K_{1,j}, K_{1,k}).$$  Fundamental to our work is the observation that by \cite{CG}, it follows that \begin{equation} gr^3_{1,2}(K_3, K_3, K_3, K_{1,i}, K_{1,j}, K_{1,k})\le gr^3(K_3, K_3, K_3)=11.\label{genupper}\end{equation}  %We begin with the larger values of $i$ first, as this will allow us to use earlier upper bound arguments in later proofs.

\begin{theorem}
If $2\le j\le k$, then $$gr^3_{1,2}(K_3, K_3, K_3, K_{1,2}, K_{1,j}, K_{1,k})=\begin{cases} 3 & \mbox{if $j=2$ and $k\ge 2$} \\ 4 & \mbox{if $j=3=k$} \\ 5 & \mbox{if $j\ge 3$ and $k\ge 4$.}\end{cases}$$
\end{theorem}

\begin{proof} Consider the following cases.  
\newline
\underline{Case 1:} Suppose that $j=2$ and $k\ge 2$.  Since all of the graphs in the arguments of $gr^3_{1,2}(K_3, K_3, K_3, K_{1,2}, K_{1,2}, K_{1,k})$ have order at least $3$, at least three vertices are needed to have one of the desired subgraphs.  Hence, $$gr^3_{1,2}(K_3, K_3, K_3, K_{1,2}, K_{1,2}, K_{1,k})\ge 3.$$ If we consider a Gallai $3$-coloring of $K_3$, at least two of the edges must receive the same color.  If there are two red or two blue edges, then a red/blue $K_{1,2}$ exists.  If there are two green edges, then they form a green $K_{1,2}$.  It follows that $$gr^3_{1,2}(K_3, K_3, K_3, K_{1,2}, K_{1,2}, K_{1,k})\le 3.$$

\underline{Case 2:} Suppose that $j=3=k$.  The Gallai $3$-coloring of $K_3$ given in Figure \ref{fig2jkcase2} avoids a monochromatic $K_3$, a red/blue $K_{1,2}$, a red/green $K_{1,3}$, and a blue/green $K_{1,3}$.  
\begin{figure}[h!]
\centering
\begin{subfigure}{.26\textwidth}
    \centering
    \includegraphics[width=1\linewidth]{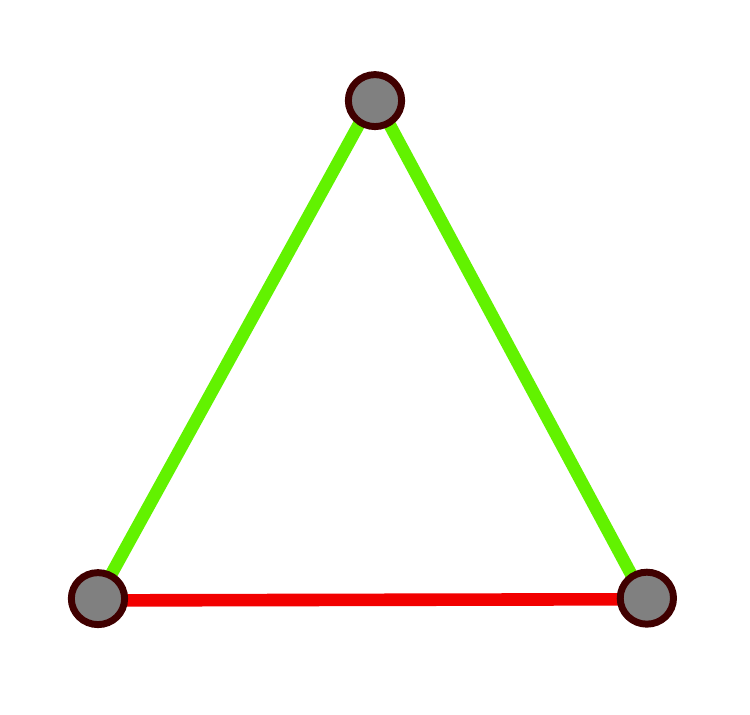}  
    \caption{}
    \label{fig2jkcase2}
\end{subfigure}\qquad
\begin{subfigure}{.28\textwidth}
    \centering
    \includegraphics[width=1\linewidth]{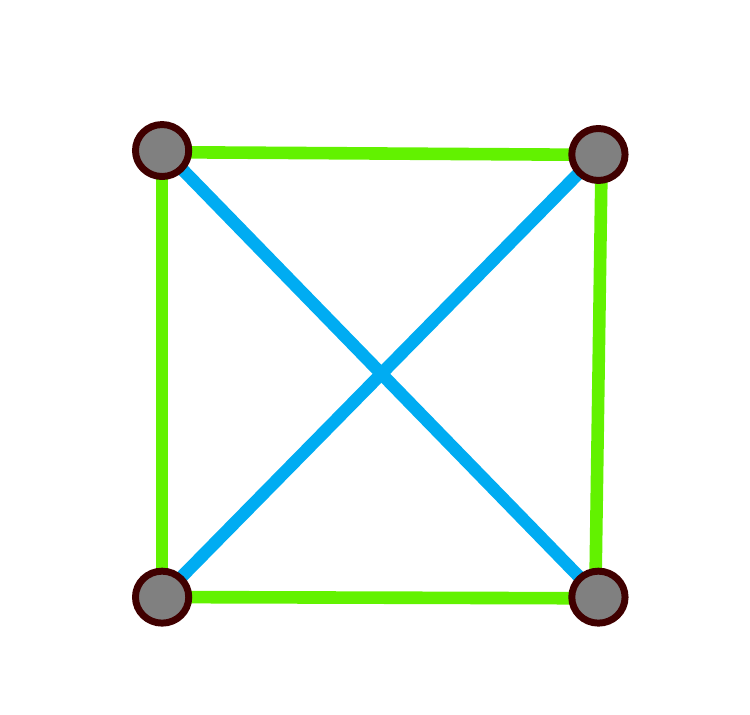}  
    \caption{}
    \label{fig2jkcase3}
\end{subfigure}
\caption{Some critical colorings corresponding to $gr^3_{1,2}(K_3, K_3, K_3, K_{1,2}, K_{1,j}, K_{1,k})$.}\label{fig2jk}
\end{figure}
It follows that $$gr^3_{1,2}(K_3, K_3, K_3, K_{1,2}, K_{1,3}, K_{1,3})\ge 4.$$  To prove the reverse inequality, consider a Gallai $3$-coloring of $K_4$.  If a red/blue $K_{1,2}$ is avoided, then every vertex must be incident with at least two green edges.  Hence, there exists a red/green $K_{1,3}$ or a blue/green $K_{1,3}$, and it follows that $$gr^3_{1,2}(K_3, K_3, K_3, K_{1,2}, K_{1,3}, K_{1,3})\le 4.$$

\underline{Case 3:} Suppose that $j\ge 3$ and $k\ge 4$.  The Gallai $3$-coloring of $K_4$ given in Figure \ref{fig2jkcase3} avoids a monochromatic $K_3$, a red/blue $K_{1,2}$, a red/green $K_{1,3}$, and a blue/green $K_{1,4}$. It follows that $$gr^3_{1,2}(K_3, K_3, K_3, K_{1,2}, K_{1,j}, K_{1,k})\ge 5.$$ To prove the reverse inequality, consider a Gallai $3$-coloring of $K_5$.  If a red/blue $K_{1,2}$ is avoided, then each vertex is incident with at most one red or blue edge.  Hence, the red/blue subgraph is a matching.  Since there are an odd number of vertices, some vertex $x$ must only be incident with green edges.  If any edge in the subgraph induced by $N_g(x)$ is green, then a green $K_3$ is formed.  If all edges in this induced subgraph are red and blue, then a red/blue $K_4$ is formed, which contains $K_{1,2}$ as a subgraph.  It follows that $$gr^3_{1,2}(K_3, K_3, K_3, K_{1,2}, K_{1,j},K_{1,k})\le 5.$$
\end{proof}

\begin{theorem}
If $3\le j\le k$, then $$gr^3_{1,2}(K_3, K_3, K_3, K_{1,3}, K_{1,j}, K_{1,k})=\begin{cases} 4 & \mbox{if $j=3=k$} \\ 5 & \mbox{if $j\in \{3,4\}$ and $k=4$} \\ 6 & \mbox{if } \begin{cases} \mbox{$j\in \{3,4\}$ and $k\ge 5$ or} \\    \mbox{$j=5=k$}\end{cases} \\ 
7 & \mbox{if $j\ge 5$ and $k\ge 6$}\end{cases}$$
\end{theorem}

\begin{proof} Consider the following cases.  

\underline{Case 1:} Suppose that $j=3=k$.  The Gallai $3$-coloring of $K_3$ given in Figure \ref{fig2jkcase2} avoids a monochromatic $K_3$ and a $K_{1,3}$ whose edges use at most two colors.
It follows that $$gr^3_{1,2}(K_3, K_3, K_3, K_{1,3}, K_{1,3}, K_{1,3})\ge 4.$$  To prove the reverse inequality, consider a Gallai 3-coloring of $K_4$ with vertex set ${a,b,c,d}$.  At least two of the edges in the subgraph induced by $\{a,b,c\}$ must be the same color.  Without loss of generality, suppose that $ab$ and $ac$ are red.  Regardless of the color of $ad$, the $K_{1,3}$-subgraph with center $a$ and leaves $b$, $c$, and $d$ uses at most two colors.

\underline{Case 2:} Suppose that $j\in \{3,4\}$ and $k=4$.  The Gallai $3$-coloring of $K_4$ given in Figure \ref{fig2jkcase3} avoids a monochromatic $K_3$, a red/blue $K_{1,3}$, a red/green $K_{1,3}$, and a blue/green $K_{1,4}$. It follows that $$gr^3_{1,2}(K_3, K_3, K_3, K_{1,3}, K_{1,3}, K_{1,4})\ge 5.$$ To prove the reverse inequality when $j=4=k$,  consider a Gallai 3-coloring of $K_5$.  If a red/blue $K_{1,3}$, a red/green $K_{1,4}$, and a blue/green $K_{1,4}$ are avoided, then every vertex must be incident with exactly one red edge, one blue edge, and two green edges.   So, the green subgraph is $2$-regular and the only $2$-regular graph of order $5$ is $C_5$.  It follows that the subgraph spanned by the red and blue edges must also be a $C_5$, forcing two adjacent edges in this cycle to be the same color.  Without loss of generality suppose that the edges $ab$ and $ac$ are either both red or both blue.  Then the $K_{1,4}$-subgraph with $a$ as the center is either a red/green $K_{1,4}$ or a blue/green $K_{1,4}$.  It follows that $$gr^3_{1,2}(K_3, K_3, K_3, K_{1,3}, K_{1,4}, K_{1,4})\le 5.$$

\underline{Case 3:} Suppose that $j\in \{3,4\}$ and $k\ge 5$.  The Gallai $3$-coloring of $K_5$ given in Figure \ref{fig3jkcase3} avoids a monochromatic $K_3$, a red/blue $K_{1,3}$, a red/green $K_{1,3}$, and a blue/green $K_{1,5}$. 
\begin{figure}[h!]
\centering
\begin{subfigure}{.28\textwidth}
    \centering
    \includegraphics[width=1\linewidth]{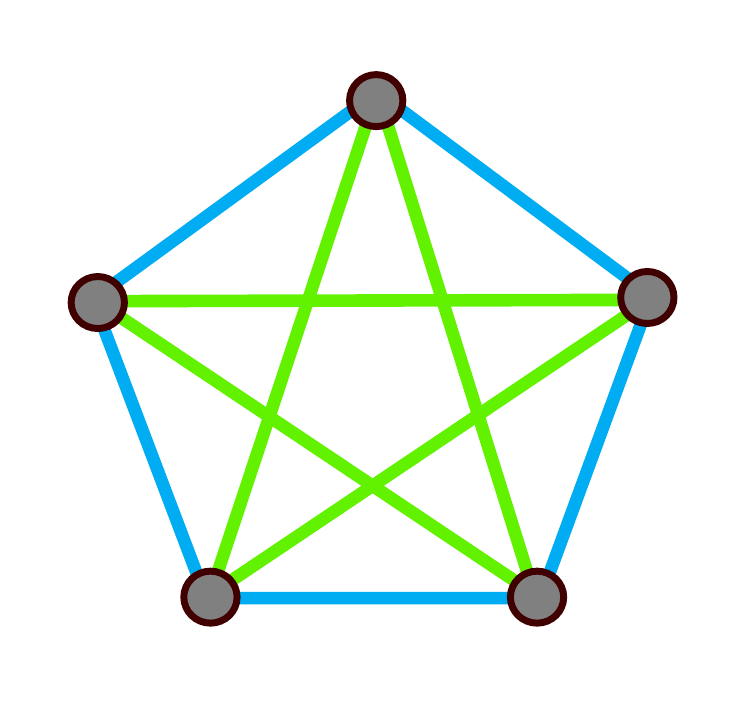}  
    \caption{}
    \label{fig3jkcase3}
\end{subfigure}\qquad
\begin{subfigure}{.28\textwidth}
    \centering
    \includegraphics[width=1\linewidth]{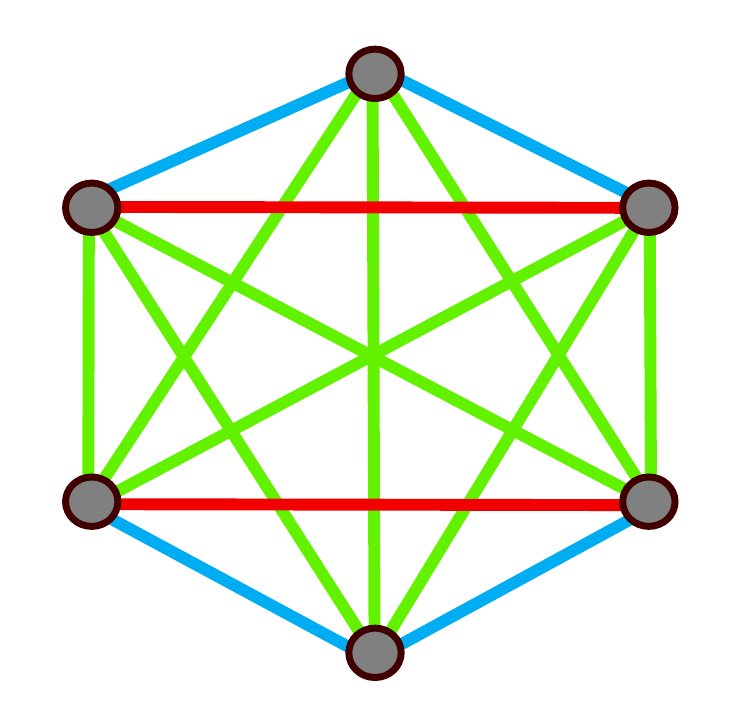}  
    \caption{}
    \label{fig3jkcase5}
\end{subfigure}\qquad
\caption{Some critical colorings corresponding to $gr^3_{1,2}(K_3, K_3, K_3, K_{1,3}, K_{1,j}, K_{1,k})$.}\label{fig3jk}
\end{figure}
It follows that $$gr^3_{1,2}(K_3, K_3, K_3, K_{1,3}, K_{1,3}, K_{1,k})\ge 6$$ To prove the reverse inequality when $j=4$ and $k\ge 5$, consider a Gallai $3$-coloring of $K_6$.  If a red/blue $K_{1,3}$ is avoided, then each vertex is incident with at most two edges that are red or blue and at least three green edges.  It follows that if any vertex is incident with a red edge, then a red/green $K_{1,4}$ is formed.  So, all edges must be blue and green and $r(K_3, K_3)=6$ \cite{GG} implies that there exists a blue $K_3$ or a green $K_3$.  It follows that  $$gr^3_{1,2}(K_3, K_3, K_3, K_{1,3}, K_{1,4}, K_{1,k})\le 6.$$

\underline{Case 4:} Assume that $j=5=k$. Similar to Case 3, the Gallai $3$-coloring of $K_5$ given in Figure \ref{fig3jkcase3} implies the lower bound $$gr^3_{1,2}(K_3, K_3, K_3, K_{1,3}, K_{1,5}, K_{1,5})\ge 6.$$ To prove the reverse inequality when $j=k=5$, consider a Gallai 3-coloring of $K_6$.  If any vertex is not incident with edges in all three colors, then it forms the center vertex for a $K_{1,5}$-subgraph whose edges use at most two colors.  So, suppose that every vertex is incident with edges in all three colors.  In order to avoid a red/blue $K_{1,3}$, every vertex must be incident with exactly one red edge, one blue edge, and three green edges.  So, the red/blue subgraph is $2$-regular, forming a subgraph that is isomorphic to $C_6$ or $C_3\cup C_3$.  If the red/blue subgraph is isomorphic to $C_6$, then the subgraph induced by three nonconsecutive vertices in the $C_6$ forms a green $K_3$.  If the red/blue subgraph is isomorphic to $C_3\cup C_3$, then it is not possible for every vertex to be incident to both a red edge and a blue edge.  It follows that $$gr^3_{1,2}(K_3, K_3, K_3, K_{1,3}, K_{1,5}, K_{1,5})\le 6.$$

\underline{Case 5:} Suppose that $j\ge 5$ and $k\ge 6$.  The Gallai $3$-coloring of $K_6$ given in Figure \ref{fig3jkcase5} avoids a monochromatic $K_3$, a red/blue $K_{1,3}$, a red/green $K_{1,5}$, and a blue/green $K_{1,6}$.  It follows that $$gr^3_{1,2}(K_3, K_3, K_3, K_{1,3}, K_{1,5}, K_{1,6})\ge 7.$$ To prove the reverse inequality when $j \ge 5$ and $k \ge 6$, consider a Gallai $3$-coloring of $K_7$.  If a red/blue $K_{1,3}$ is avoided, then each vertex is incident with at most two red or blue edges and at least four green edges.  Without loss of generality, suppose that edges $ab$, $ac$, $ad$, and $ae$ are green.  Ifthe subgraph induced by $\{b,c,d,e\}$ contains a green edge, then that edge, along with vertex $a$, forms a green $K_3$.  If no such green edge exists, then a red/blue $K_{1,3}$ can be formed with center vertex $b$ and leaves $c$, $d$, and $e$.  It follows that $$gr^3_{1,2}(K_3, K_3, K_3, K_{1,3}, K_{1,j}, K_{1,k})\le 7.$$ 
\end{proof}

\begin{theorem}
If $4\le j\le k$, then $$gr^3_{1,2}(K_3, K_3, K_3, K_{1,4}, K_{1,j}, K_{1,k})=
\begin{cases} 5 & \mbox{if $j = 4 = k$} \\ 
6 & \mbox{if } \begin{cases} \mbox{$j = 4$ and $k =5$ or} \\ \mbox{$j=5=k$} \end{cases} \\
7 & \mbox{if } \begin{cases} \mbox{$j \in\{4,5\}$ and $k \ge 6$ or} \\ \mbox{$j=6=k$} \end{cases} \\
%7 & \mbox{if $j=5$ and $k\ge 6$} \\ 
%7 & \mbox{if $j=6$ and $k=6$} \\ 
9 & \mbox{if $j\ge6$ and $k\ge7$} \\ \end{cases}$$
\end{theorem}

\begin{proof} Consider the following cases.

\underline{Case 1:} Assume that $j=4=k$.  The Gallai $3$-coloring of $K_4$ given in Figure \ref{fig4jkcase1} avoids a monochromatic $K_3$ and a $K_{1,4}$ whose edges use at most two colors.

\begin{figure}[h!]
\centering
\begin{subfigure}{.28\textwidth}
    \centering
    \includegraphics[width=1\linewidth]{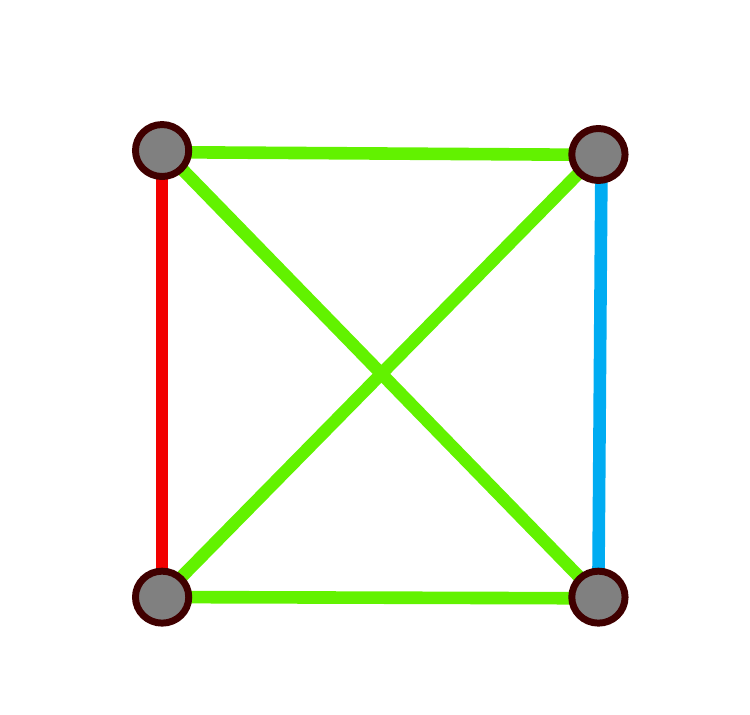}  
    \caption{}
    \label{fig4jkcase1}
\end{subfigure}\qquad\quad
\begin{subfigure}{.28\textwidth}
    \centering
    \includegraphics[width=1\linewidth]{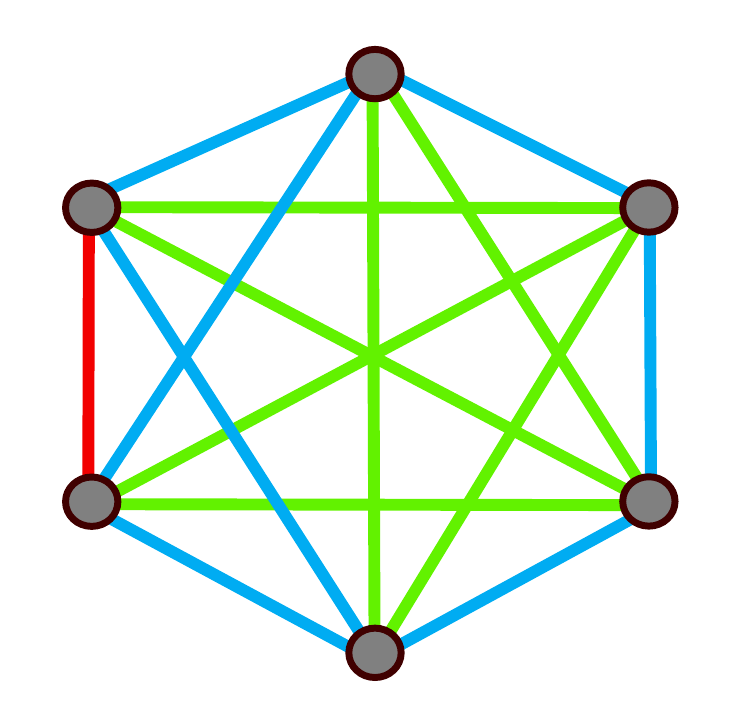} %Figure to be determined 
    \caption{}
    \label{fig4jkcase3}
\end{subfigure}\qquad
\begin{subfigure}{.4\textwidth}
    \centering
    \includegraphics[width=1\linewidth]{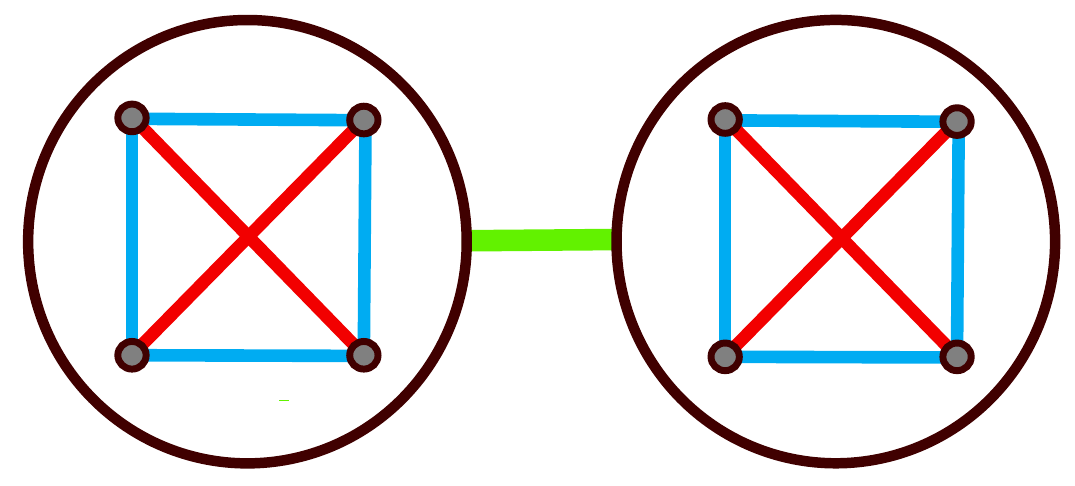}  
    \caption{}
    \label{fig4jkcase4}
\end{subfigure}
\caption{Some critical colorings corresponding to $gr^3_{1,2}(K_3, K_3, K_3, K_{1,4}, K_{1,j}, K_{1,k})$.}\label{fig4jk}
\end{figure}
It follows that $$gr^3_2(K_3, K_3, K_3, K_{1,4}, K_{1,4}, K_{1,4})\ge 5.$$  To prove the reverse inequality, consider a Gallai $3$-coloring of $K_5$.   If a $K_{1,4}$-subgraph whose edges use at most two colors is avoided, then every vertex is incident with edges in all three colors.  Without loss of generality, suppose that 
edges $ab$ and $ac$ are red, $ad$ is blue, and $ae$ is green.  In order to avoid a red $K_3$, edge $bc$ cannot be red, so assume it is blue.  Avoiding a red/blue $K_{1,4}$ forces one of $bd$ and $be$ to be green.  If $bd$ is green, then the subgraph induced by $\{a,b,d\}$ is a rainbow triangle.  Thus, $be$ must be green.  Similarly, avoiding a red/blue $K_{1,4}$ forces one of $cd$ and $ce$ to be green, and avoiding a rainbow triangle makes $ce$ green.  Now, the $K_{1,4}$-subgraph with center $e$ and leaves $a$, $b$, $c$, and $d$ uses at most two colors, one of which is green.  It follows that $$gr^3_2(K_3, K_3, K_3, K_{1,4}, K_{1,4}, K_{1,4})\le 5.$$    

\underline{Case 2:} Assume that $j=4$ and $k=5$.  The Gallai $3$-coloring of $K_5$ given in Figure \ref{fig3jkcase3} avoids a monochromatic $K_3$, a red/blue $K_{1,4}$, a red/green $K_{1,4}$, and a blue/green $K_{1,5}$.  It follows that $$gr^3_2(K_3, K_3, K_3, K_{1,4}, K_{1,4}, K_{1,5})\ge 6.$$  To prove the reverse inequality, consider a Gallai $3$-coloring of $K_6$, with base graph $\mathcal{B}$ chosen to have minimal order.  If a monochromatic $K_3$ is avoided, then Theorem \ref{Gallaistruct}, Lemma \ref{not3}, and $r(K_3, K_3)=6$ \cite{GG} imply that $|V(\mathcal{B})|\in \{2,4,5\}$, resulting in the following subcases.

\underline{Subcase 2.1:} Suppose that $|V(\mathcal{B})|=2$.   Regardless of the color of the edge in $\mathcal{B}$, both blocks must have order $3$, otherwise, a monochromatic $K_{1,4}$ can be formed with leaves in the larger block and center in the smaller block.  In this case, either a red/blue $K_{1,4}$ or a red/green $K_{1,4}$ exists.  Assuming that both blocks have order $3$, note that no edge in either block is the same color as the edge in $\mathcal{B}$, as such an edge, along with a single vertex from the other block, would form  a monochrmatic $K_3$.  Without loss of generality, suppose that $\{a,b,c\}$ is the vertex set for one block and $\{d,e,f\}$ is the vertex set for the other block.  Two of the edges in the subgraph induced by $\{a,b,c\}$ must be the same color.  If $ab$ and $ac$ are the same color, then the $K_{1,5}$-subgraph with center $a$ and leaves $b$, $c$, $d$, $e$, and $f$ uses at most two colors.

\underline{Subcase 2.2:} Suppose that $|V(\mathcal{B})|\in \{4,5\}$.  As there are only six vertices in total, some block must contain only one vertex.  Such a vertex then forms the center of a $K_{1,5}$-subgraph whose edges use at most two colors.

In both subcases, we find that there exists a monochromatic $K_3$, a red/blue $K_{1,4}$, a red/green $K_{1,4}$, or a blue/green $K_{1,5}$, from which it follows that $$gr_{1,2}^3(K_3, K_3, K_3, K_{1,4}, K_{1,4}, K_{1,5})\le 6.$$

\underline{Case 3:} Suppose that $j=5=k$. The Gallai $3$-coloring of $K_5$ given in Figure \ref{fig3jkcase3} avoids a monochromatic $K_3$, a red/blue $K_{1,4}$, a red/green $K_{1,5}$, and a blue/green $K_{1,5}$. It follows that $$gr^3_{1,2}(K_3, K_3, K_3, K_{1,4}, K_{1,5}, K_{1,5})\ge 6.$$ To prove the reverse inequality, consider a Gallai $3$-coloring of $K_6$  with base graph $\mathcal{B}$, chosen to have minimal order.  If a monochromatic $K_3$ is avoided, then Theorem \ref{Gallaistruct}, Lemma \ref{not3}, and $r(K_3, K_3)=6$ \cite{GG} imply that $|V(\mathcal{B})|\in \{2,4,5\}$, resulting in the following subcases.

\underline{Subcase 3.1:} Suppose that $|V(\mathcal{B})|=2$.  If either block has order $5$, then selecting the vertex in the smaller block as the center and the vertices in the larger block as the leave, one obtains a monochromatic $K_{1,5}$.  Hence, there exists a red/blue $K_{1,4}$ or a red/green $K_{1,5}$.  If one block has order $4$ and the other block has order $2$, then assume that their vertex sets are given by $X=\{a,b\}$ and $Y=\{c,d,e,f\}$.  Regardless of the color of edge $ab$ or the edges joining $X$ and $Y$, the $K_{1,5}$-subgraph with center $a$ and leaves $b$, $c$, $d$, $e$, and $f$ uses at most two colors.  The only other possibility is that both blocks have order $3$.  In this case, suppose that the vertex sets for the blocks are given by $X=\{a,b,c\}$ and $Y=\{d,e,f\}$.  At least two of the edges in the subgraph induced by $X$ are the same color.  Without loss of generality, suppose that $ab$ and $ac$ are the same color.  Then the $K_{1,5}$-subgraph with center $a$ and leaves $b$, $c$, $d$, $e$, and $f$ uses at most two colors.

\underline{Subcase 3.2:} Suppose that $|V(\mathcal{B})|\in \{4,5\}$.  As there are only six vertices, some block contains only one vertex, and this vertex serves as the center vertex for a $K_{1,5}$-subgraph whose edges use at most two colors.

In both subcases, we find that there exists a monochromatic $K_3$, a red/blue $K_{1,4}$, a red/green $K_{1,5}$ or a blue/green $K_{1,5}$, from which it follows that 
$$gr^3_{1,2}(K_3, K_3, K_3, K_{1,4}, K_{1,5}, K_{1,5})\le 6.$$

\underline{Case 4:} Assume that $j\in \{4,5\}$ and $k\ge 6$.  The Gallai $3$-coloring of $K_6$ given in Figure \ref{fig4jkcase3} avoids a monochromatic $K_3$, a red/blue $K_{1,4}$, a red/green $K_{1,4}$, and a blue/green $K_{1,k}$. It follows that $$gr^3_2(K_3, K_3, K_3, K_{1,4}, K_{1,4}, K_{1,k})\ge 7.$$  To prove the reverse inequality when $j=5$ and $k\ge 6$, consider a Gallai $3$-coloring of $K_7$ with base graph $\mathcal{B}$, chosen to have minimal order.  If a monochromatic $K_3$ is avoided, then Theorem \ref{Gallaistruct}, Lemma \ref{not3}, and $r(K_3, K_3)=6$ \cite{GG} imply that $|V(\mathcal{B})|\in \{2,4,5\}$, resulting in the following subcases.

\underline{Subcase 4.1:} Suppose that $|V(\mathcal{B})|=2$.  By Lemma \ref{not5inB2}, neither block can have more than five vertices without producing a monochromatic $K_3$.  Also, the pigeonhole principle implies that one block must have order at least $4$.  If one block has order $5$, then a monochromatic $K_{1,5}$-subgraph can be formed by selecting a center vertex from the smaller block and the leaves from the larger block.  Such a star can be viewed as either a red/blue $K_{1,5}$ or a red/green $K_{1,5}$.  So, suppose that one block has order $4$ and the other block has order $3$.  Without loss of generality, let the vertex sets for the blocks are given by $X=\{a,b,c,d\}$ and $Y=\{e,f,g\}$.  If the edge in $\mathcal{B}$ is red or blue, then no edge in that color exists in either block without forming a monochromatic $K_3$.  If a green $K_3$ is avoided, then the subgraph induced by $X$ must contain a red or blue edge (suppose $ab$ is red or blue), which is the opposite color of the edge in $\mathcal{B}$.  Then a red/blue $K_{1,4}$-subgraph can be formed with center $a$ and leaves $b$, $e$, $f$, and $g$.  If the edge in $\mathcal{B}$ is green, then no green edge can appear in either block.  Avoiding a blue $K_3$ requires that some edge in the subgraph induced by $Y$ be red (suppose $ef$ is red).  A red/green $K_{1,5}$ can then be formed with center $e$ and leaves $a$, $b$, $c$, $d$, and $f$.  

\underline{Subcase 4.2:} Suppose that $|V(\mathcal{B})|=4$.  Lemma \ref{not3inblock4/5} implies that each block contains at most two vertices.  As there are only seven vertices in total, some block has order $1$ and the other blocks have order $2$.  Without loss of generality, suppose that the vertex sets for the blocks are given by $W=\{a\}$, $X=\{b,c\}$, $Y=\{d,e\}$, and $Z=\{f,g\}$.  If the edges in $\mathcal{B}$ are red and blue or red and green, then a red/blue $K_{1,6}$ or a red/green $K_{1,6}$ can be formed with center vertex $a$ and leaves $b$, $c$, $d$, $e$, $f$, and $g$.  So, assume that the edges in $\mathcal{B}$ are blue and green, and note that by the minimality of $\mathcal{B}$, each vertex in $\mathcal{B}$ must be incident with both a blue edge and a green edge.  Avoiding a monochromatic $K_3$ forces the edges within the blocks $X$, $Y$, and $Z$ to be red.  The three vertices in $\mathcal{B}$ that correspond with $X$, $Y$, and $Z$ must join with at least two edges of the same color (among blue and green)  For example, if the edges joining $X$ to $Y$ and $X$ to $Z$ are the same color, then the $K_{1,5}$-subgraph with center $b$ and leaves $c$, $d$, $e$, $f$, and $g$ uses at most two colors, one of which is red.

\underline{Subcase 4.3:} Suppose that $|V(\mathcal{B})|=5$.  Lemma \ref{not3inblock4/5} implies that each block contains at most two vertices.  As there are only seven vertices in total, three blocks have order $1$ and two blocks have order $2$.  Avoiding a red/blue $K_{1,4}$ and a red/green $K_{1,5}$ forces the edges in $\mathcal{B}$ to be blue and green, and the minimality of $\mathcal{B}$ implies that each vertex in $\mathcal{B}$ is incident with a blue edge and a green edge.  It follows that the blocks of order $2$ each contain a red edge.  If $\mathcal{B}$ avoids a monochromatic $K_3$, then it must be isomorphic to the unique critical coloring for $r(K_3, K_3)=6$ shown in Figure \ref{fig3jkcase3} (e.g., see \cite{GY}).  Without loss of generality, suppose that the vertex sets for the blocks are given by $U=\{a\}$, $W=\{b\}$, $X=\{c\}$, $Y=\{d,e\}$, and $Z=\{f,g\}$.  If the edges joining $Y$ and $Z$ are all blue, then $Y$ must join to exactly one of $U$, $W$, or $X$ with blue edges.  If we assume that the edges joining $X$ and $Y$ are blue, then a red/blue $K_{1,4}$-subgraph exists with center $d$ and leaves $c$, $e$, $f$, and $g$.   If the the edges joining $Y$ and $Z$ are all green, then both $Y$ and $Z$ must join to one of $U$, $W$, and $X$ with only blue edges.  If we assume that the edges joining $X$ to $Y\cup Z$ are all blue, then a red/blue $K_{1,4}$ can be formed with center $c$ and leaves $d$, $e$, $f$, and $g$.

In all subcases, we find that there exists a monochromatic $K_3$, a red/blue $K_{1,4}$, or a red/green $K_{1,5}$, from which it follows that $$gr^3_2(K_3, K_3, K_3, K_{1,4}, K_{1,5}, K_{1,k})\le 7.$$

\underline{Case 5}  Assume that $j=6$ and $k=6 $.  The Gallai $3$-coloring of $K_6$ given in Figure \ref{fig4jkcase3} avoids a monochromatic $K_3$, a red/blue $K_{1,4}$, a red/green $K_{1,6}$, and a blue/green $K_{1,6}$. It follows that $$gr_{1,2}^3(K_3, K_3, K_3, K_{1,4}, K_{1,6}, K_{1,6})\ge 7.$$ To prove the reverse inequality, consider a Gallai $3$-coloring of $K_7$ with base graph $\mathcal{B}$, chosen to have minimal order.  If a monochromatic $K_3$ is avoided, then Theorem \ref{Gallaistruct}, Lemma \ref{not3}, and $r(K_3, K_3)=6$ \cite{GG} imply that $|V(\mathcal{B})|\in \{2,4,5\}$, resulting in the following subcases.

\underline{Subcase 5.1} Suppose that $|V(\mathcal{B})|=2$.  By Lemma \ref{not5inB2}, neither block can have more than five vertices without producing a monochromatic $K_3$.  Also, the pigeonhole principle implies that one block must have order at least $4$.  If one block has order $5$, then a $K_{1,6}$-subgraph whose edges use at most two colors can be formed by selecting a center vertex from the smaller block and letting the other six vertices be the leaves.  So, suppose that one block has order $4$ and the other block has order $3$.  Without loss of generality, let the vertex sets for the blocks are given by $X=\{a,b,c,d\}$ and $Y=\{e,f,g\}$.  Regardless of the color of the edge in $\mathcal{B}$, no edge in that color exists in either block without forming a monochromatic $K_3$.   At least two of the edges in the subgraph induced by $Y$ are the same color (suppose they are $ef$ and $eg$).  Then a $K_{1,6}$-subgraph whose edges use at most two colors can be formed with center $e$ and leaves $a$, $b$, $c$, $d$, $f$, and $g$.

\underline{Subcase 5.2} Suppose that $|V(\mathcal{B})|\in \{4,5\}$.  Lemma \ref{not3inblock4/5} implies that each block contains at most two vertices.  As there are only seven vertices in total, some block has order $1$.
The $K_{1,6}$-subgraph with this vertex as the center and all other vertices as the leaves uses at most two colors.

In both subcases, we find that there exists a monochromatic $K_3$, a red/blue $K_{1,4}$, a red/green $K_{1,j}$, or a blue/green $K_{1,k}$.  It follows that $$gr^3_{1,2}(K_3, K_3, K_3, K_{1,4}, K_{1,6}, K_{1,6})\le 7.$$

\underline{Case 6} Assume that $j\ge6$ and $k\ge7 $.  The Gallai $3$-coloring of $K_8$ given in Figure \ref{fig4jkcase4} avoids a monochromatic $K_3$, a red/blue $K_{1,4}$, a red/green $K_{1,6}$, and a blue/green $K_{1,7}$.  It follows that $$gr^3_2(K_3, K_3, K_3, K_{1,4}, K_{1,j}, K_{1,k})\ge 9.$$ To prove the reverse inequality, consider a Gallai $3$-coloring of $K_9$ with base graph $\mathcal{B}$, chosen to have minimal order.  If a monochromatic $K_3$ is avoided, then Theorem \ref{Gallaistruct}, Lemma \ref{not3}, and $r(K_3, K_3)=6$ \cite{GG} imply that $|V(\mathcal{B})|\in \{2,4,5\}$, resulting in the following subcases.

\underline{Subcase 6.1} Suppose that $|V(\mathcal{B})|=2$.  By Lemma \ref{not5inB2}, neither block can have more than five vertices without producing a monochromatic $K_3$.  Also, the pigeonhole principle implies that one block must have order at least $5$.  Without loss of generality, suppose that the vertex sets for the blocks are given by $X=\{a,b,c,d,e\}$ and $Y=\{f,g,h,i\}$.  If the edge in $\mathcal{B}$ is red or blue, then a red/blue $K_{1,4}$ is formed by selecting any vertex as the center and four vertices from the other block as leaves.  So, assume that the edge in $\mathcal{B}$ is green.  If a green $K_3$ is avoided, then neither block can contain a green edge.  Since the subgraph induced by $X$ is a red/blue $K_5$, it contains a red/blue $K_{1,4}$ as a subgraph. 

\underline{Subcase 6.2} Suppose that $|V(\mathcal{B})|=4$.  By the pigeonhole principle, some block must contain at least three vertices.  Lemma \ref{not3inblock4/5} implies that such a block contains a monochromatic $K_3$.

\underline{Subcase 6.3} Suppose that $|V(\mathcal{B})|=5$.  Lemma \ref{not3inblock4/5} implies that each block contains at most two vertices.  So, assume that one block has order $1$ and the other four blocks have order $2$.  If $\mathcal{B}$ avoids a monochromatic $K_3$, then each of its two colors must span a $C_5$-subgraph as this is the unique critical coloring for $r(K_3, K_3)$ (see \cite{GY}).  One of the two colors used in $\mathcal{B}$ must be red or blue.  Without loss of generality, let $X$, $Y$, and $Z$ be three blocks of order $2$ such that the edges that join $X$ to $Y\cup Z$ are all red or blue.  Then a red/blue $K_{1,4}$-subgraph is formed by selecting a vertex from $X$ as the center and the four vertices in $Y\cup Z$ as the leaves.

In all three subcases, we find that there exists a monochromatic $K_3$ or a red/blue $K_{1,4}$.  It follows that $$gr^3_{1,2}(K_3, K_3, K_3, K_{1,4}, K_{1,j}, K_{1,k})\le 9.$$ 
\end{proof}

\begin{theorem}
If $5\le j\le k$, then 
$$gr^3_{1,2}(K_3, K_3, K_3, K_{1,5}, K_{1,j}, K_{1,k})=\begin{cases} 6 & \mbox{if $j=5=k$} \\ 
7 & \mbox{if } \begin{cases} \mbox{$j=5$ and $k=6$ or} \\ \mbox{$j=6=k$} \end{cases} \\
8 & \mbox{if $j=5$ and $k\ge7$} \\
9 & \mbox{if } \begin{cases} \mbox{$j=6$ and $k\ge7$ or} \\ \mbox{$j=7=k$}\end{cases} \\  
10 & \mbox{if $j=7$ and $k\ge 8$} \\ 
11 & \mbox{if $j\ge8 $ and $k\ge 8$.} \\  \end{cases}$$
\end{theorem}

\begin{proof} Consider the following cases.

\underline{Case 1:} Assume that $j=5=k$.  The Gallai $3$-coloring of $K_5$ given in Figure \ref{fig3jkcase3} avoids a monochromatic $K_3$, and a $K_{1,5}$ whose edges use at most two colors.  It follows that $$gr^3_2(K_3, K_3, K_3, K_{1,5}, K_{1,5}, K_{1,5})\ge 6.$$ To prove the reverse inequality, consider a Gallai $3$-coloring of $K_6$  with base graph $\mathcal{B}$, chosen to have minimal order.  If a monochromatic $K_3$ is avoided, then Theorem \ref{Gallaistruct}, Lemma \ref{not3}, and $r(K_3, K_3)=6$ \cite{GG} imply that $|V(\mathcal{B})|\in \{2,4,5\}$.  If $|V(\mathcal{B})|\in \{4,5\}$, then one block contains a single vertex, and that vertex forms the center vertex for a $K_{1,5}$ whose edges use at most two colors.
So, assume that $|V(\mathcal{B})|=2$.   Without loss of generality, suppose that the edge in $\mathcal{B}$ is red and denote by $X$ and $Y$ the vertex sets for the blocks, with $|X|\ge |Y|$.  If $|X|=5$, then the vertex in $Y$ is incident with five red edges, forming a red $K_{1,5}$.  If $|X|=4$ and $x,y\in Y$, then the $K_{1,5}$-subgraph with center $x$ and leaves $\{y\}\cup X$ is either red/blue or red/green.  So, assume that $|X|=3=|Y|$.  If a red $K_2$ is avoided, then the edges in the subgraphs induced by $X$ and $Y$ are blue or green.  At least two of the edges in the subgraph induced by $X$ must be the same color.  Without loss of generality, suppose that $xy$ and $xz$ are blue edges in the subgraph induced by $X$.  Then a red/blue $K_{1,5}$ can be formed with center $x$ and leaves $\{y,z\}\cup Y$.  It follows that $$gr^3_{1,2}(K_3, K_3, K_3, K_{1,5}, K_{1,5}, K_{1,5})\le 6.$$

\underline{Case 2:}  Assume that $j=5$ and $k=6 $.  The Gallai $3$-coloring of $K_6$ given in Figure \ref{fig4jkcase3} avoids a monochromatic $K_3$, a red/blue $K_{1,5}$, a red/green $K_{1,5}$, and a blue/green $K_{1,6}$. It follows that $$gr^3_2(K_3, K_3, K_3, K_{1,5}, K_{1,5}, K_{1,6})\ge 7.$$  To prove the reverse inequality, consider a Gallai $3$-coloring of $K_7$ with base graph $\mathcal{B}$, chosen to have minimal order.  If a monochromatic $K_3$ is avoided, then Theorem \ref{Gallaistruct}, Lemma \ref{not3}, and $r(K_3, K_3)=6$ \cite{GG} imply that $|V(\mathcal{B})|\in \{2,4,5\}$.  If $|V(\mathcal{B})|\in \{4,5\}$, then one block contains a single vertex, and that vertex forms the center vertex for a $K_{1,6}$ whose edges use at most two colors.  So, assume that $|V(\mathcal{B})|=2$ and denote the vertex sets for the blocks by $X$ and $Y$.  Without loss of generality, suppose that $|X|\ge |Y|$.  If a monochromatic $K_3$ is avoided, then by Lemma \ref{not5inB2}, neither block can have order $6$.  If $|X|=5$ and $x,y\in Y$, then regardless of the color of edge $xy$, the $K_{1,6}$-subgraph with center $x$ and leaves $\{y\}\cup X$ uses at most two colors.  So, assume that $|X|=4$ and $|Y|=3$.  At least two of the edges in the subgraph induced by $Y$ are the same color.  If $xy$ and $xz$ are the same color, where $x,y,z\in Y$, then the $K_{1,6}$-subgraph with center $x$ and leaves $\{y,z\}\cup X$ uses at most two colors.  It follows that $$gr^3_{1,2}(K_3, K_3, K_3, K_{1,5}, K_{1,5}, K_{1,6})\le 7.$$

\underline{Case 3:} Assume that $j = 6$ and $k = 6 $.  The Gallai $3$-coloring of $K_6$ given in Figure \ref{fig4jkcase3} avoids a monochromatic $K_3$, a red/blue $K_{1,5}$, a red/green $K_{1,6}$, and a blue/green $K_{1,6}$. It follows that $$gr^3_2(K_3, K_3, K_3, K_{1,5}, K_{1,6}, K_{1,6})\ge 7.$$ To prove the reverse inequality, consider a Gallai $3$-coloring of $K_7$, with base graph $\mathcal{B}$, chosen to have minimal order.  If a monochromatic $K_3$ is avoided, then Theorem \ref{Gallaistruct}, Lemma \ref{not3}, and $r(K_3, K_3)=6$ \cite{GG} imply that $|V(\mathcal{B})|\in \{2,4,5\}$, leading to the following subcases.

\underline{Subcase 3.1:} Suppose that $|V(\mathcal{B})|=2$ and denote the vertex sets for the blocks by $X$ and $Y$.  Without loss of generality, suppose that $|X|\ge |Y|$.  If a monochromatic $K_3$ is avoided, then by Lemma \ref{not5inB2}, neither block can have order $6$.  If $|X|=5$ and $x,y\in Y$, then the $K_{1,6}$-subgraph with center $x$ and leaves in $\{y\}\cup X$ uses at most two colors.  So, assumet that $|X|=4$ and $|Y|=3$.  At least two of the edges in the subgraph induced by $Y$ are the same color.  Without loss of generality, suppose that $xy$ and $xz$ are the same color, where $x,y,z\in Y$.  Then the $K_{1,6}$-subgraph with center $x$ and leaves in $\{y,z\}\cup X$ uses at most two colors.

\underline{Subcase 3.2:} Suppose that $|V(\mathcal{B})|\in \{4,5\}$.  If a monochromatic $K_3$ is avoided, then Lemma \ref{not3inblock4/5} implies that each block has order $2$.  Since there are only seven vertices, some block contains only one vertex (call it $x$).  Then the $K_{1,6}$-subgraph with $x$ as the center and the other six vertices as leaves uses at most two colors.

In both subcases, we find that there exists a monochromatic $K_3$ or a $K_{1,6}$ whose edges use at most two colors.  It follows that $$gr^3_{1,2}(K_3, K_3, K_3, K_{1,5}, K_{1,6}, K_{1,6})\le 7.$$

\underline{Case 4:}  Assume that $j=5$ and $k\ge7 $.  The Gallai $3$-coloring of $K_7$ given in Figure \ref{fig4jkcase4} avoids a monochromatic $K_3$, a red/blue $K_{1,5}$, a red/green $K_{1,5}$, and a blue/green $K_{1,7}$. It follows that $$gr^3_2(K_3, K_3, K_3, K_{1,5}, K_{1,5}, K_{1,k})\ge 8.$$ To prove the reverse inequality, consider a Gallai $3$-coloring of $K_8$ with base graph $\mathcal{B}$, chosen to have minimal order.  If a monochromatic $K_3$ is avoided, then Theorem \ref{Gallaistruct}, Lemma \ref{not3}, and $r(K_3, K_3)=6$ \cite{GG} imply that $|V(\mathcal{B})|\in \{2,4,5\}$, leading to the following subcases.

\underline{Subcase 4.1:}  Suppose that $|V(\mathcal{B})|=2$ and denote the vertex sets for the blocks by $X$ and $Y$.  Without loss of generality, suppose that $|X|\ge |Y|$.  If a monochromatic $K_3$ is avoided, then by Lemma \ref{not5inB2}, neither block can have order $6$.  If $|X|=5$ and $y\in Y$, then if the edge in $\mathcal{B}$ is red or blue, a red/blue $K_{1,5}$-subgraph is formed with center $y$ and leaves in $X$.  If the edge in $\mathcal{B}$ is green, then a red/green $K_{1,5}$-subgraph is formed with center $y$ and leaves in $X$.  So, assume that $|X|=4$ and $|Y|=4$.  If the edge in $\mathcal{B}$ is red, then no red edge can occur in the blocks without forming a red $K_3$.  So, the subgraph induced by $X$ is a blue/green $K_4$, which must have two adjacent edges of the same color.  Without loss of generality, suppose that that $xy$ and $xz$ are the same color, where $x,y,z\in X$.  Then the $K_{1,5}$-subgraph with center $x$ and leaves $\{y,z\}\cup Y$ is either red/blue or red/green.  If the edge in $\mathcal{B}$ is blue or green, then no edge in either block can be that color.  If a red edge exists in either block (say, $xy$ is red, where $x,y\in X$), then the $K_{1,5}$-subgraph with center $x$ and leaves $\{y\}\cup Y$ is red/blue or red/green. 

\underline{Subcase 4.2:}  Suppose that $|V(\mathcal{B})|=4$ and denote the vertex sets for the blocks by $W$, $X$, $Y$, and $Z$.  If a monochromatic $K_3$ is avoided, then Lemma \ref{not3inblock4/5} implies that each block has order $2$.  If $\mathcal{B}$ is red/blue or red/green, then selecting a single vertex from one block as the center and five vertices from other blocks as leaves, results in a red/blue or red/green $K_{1,5}$.  So, assume that the edges in $\mathcal{B}$ are blue and green, and note that by the minimality of $\mathcal{B}$, every vertex in $\mathcal{B}$ must be incident with both a blue and a green edge.  Avoiding a monochromatic $K_3$ forces the edges within the blocks to all be red.  Among the three edges in $\mathcal{B}$ that join to the vertex corresponding with $X$, two must be the same color.  Without loss of generality, assume that the edges joining $X$ and $Y$ are the same color as the edges joining $X$ and $Z$.  Also assum that $x,y\in X$.  Then the $K_{1,5}$-subgraph with center $x$ and leaves $\{y\}\cup Y\cup Z$ is red/blue or red/green.  

\underline{Subcase 4.3:}  Suppose that $|V(\mathcal{B})|=5$ and denote the vertex sets for the blocks by $U$, $W$, $X$, $Y$, and $Z$.  If a monochromatic $K_3$ is avoided, then Lemma \ref{not3inblock4/5} implies that two blocks have order $1$ and three blocks have order $2$.  Without loss of generality suppose that $|U|=|W|=1$ and $|X|=|Y|=|Z|=2$, with $u\in U$.  If the edges in $\mathcal{B}$ are red/blue or red/green, then the $K_{1,5}$ subgraph with center $u$ and leaves $W\cup X\cup Y$ is red/blue or red/green.  So, assume that the edges in $\mathcal{B}$ and by the minimality of $\mathcal{B}$, each vertex in 
$\mathcal{B}$ is incident with at least one blue edge and at least one green edge.  So, if a monochromatic $K_3$ is avoided, the edges in the blocks must all be red.  The $K_3$ subgraph of $\mathcal{B}$ corresponding with $X$, $Y$, and $Z$ must have two edges that are the same color.  Without loss of generality, assume that the edges joining $X$ and $Y$ and the edges joining $X$ and $Z$ are all the same color.  If $x,y\in X$, then the $K_{1,5}$-subgraph with center $x$ and leaves $\{y\}\cup Y\cup Z$ is red/blue or red/green.  

In all three subcases, we find that there exists a monochromatic $K_3$, a red/blue $K_{1,5}$, or a red/green $K_{1,5}$.  It follows that $$gr^3_{1,2}(K_3, K_3, K_3, K_{1,5}, K_{1,5}, K_{1,k})\le 8.$$

\underline{Case 5:}  Assume that $j=6$ and $k\ge7 $.  The Gallai $3$-coloring of $K_8$ given in Figure \ref{fig4jkcase4} avoids a monochromatic $K_3$, a red/blue $K_{1,5}$, a red/green $K_{1,6}$, and a blue/green $K_{1,k}$. It follows that $$gr^3_2(K_3, K_3, K_3, K_{1,5}, K_{1,6}, K_{1,7})\ge 9.$$ To prove the reverse inequality for $k\ge 7$, consider a Gallai $3$-coloring of $K_9$ with base graph $\mathcal{B}$, chosen to have minimal order.  If a monochromatic $K_3$ is avoided, then Theorem \ref{Gallaistruct}, Lemma \ref{not3}, and $r(K_3, K_3)=6$ \cite{GG} imply that $|V(\mathcal{B})|\in \{2,4,5\}$, leading to the following subcases.

\underline{Subcase 5.1:}  Suppose that $|V(\mathcal{B})|=2$ and denote the vertex sets for the blocks by $X$ and $Y$.  Without loss of generality, suppose that $|X|\ge |Y|$.   If a monochromatic $K_3$ is avoided, then by Lemma \ref{not5inB2}, neither block can have order $6$.  So, assume that $|X|=5$ and $|Y|=4$.  The subgraph induced by $Y$ cannot have any edges in the same color as the edge in $\mathcal{B}$ and there must exist at least two adjacent edges in this subgraph that are the same color.  Without loss of generality, suppose that $xy$ and $xz$ are the same color, where $x,y,z\in Y$.  Then the $K_{1,7}$-subgraph with center $x$ and leaves in $\{y,z\}\cup X$ uses at most two colors.  If it is red/blue or red/green, we are done, so assume it is blue/green.  Then the subgraph induced by $X$ is either red/blue or red/green, and since a monochromatic $K_3$ is avoided, it must contain a red $C_5$.  In particular, there exist two adjacent red edges $ab$ and $ac$ in the subgraph induced by $X$.  So, the $K_{1,6}$-subgraph with center $a$ and leaves in $\{b,c\}\cup Y$ is either red/blue or red/green.

\underline{Subcase 5.2:}  Suppose that $|V(\mathcal{B})|=4$.  By the pigeonhole principle, some block contains at least three vertices.  By Lemma \ref{not3inblock4/5} such a block contains a monochromatic $K_3$.

\underline{Subcase 5.3:}  Suppose that $|V(\mathcal{B})|=5$.  If a monochromatic $K_3$ is avoided, then Lemma \ref{not3inblock4/5} implies that one block has order $1$ and four blocks have order $2$.  The $K_{1,8}$-subgraph with center vertex corresponding with the block of order $1$ and the other eight vertices as leaves uses at most two colors.  So, if $\mathcal{B}$ uses the colors red and blue or red and green, then a $K_{1,8}$ in those colors exists.  So, assume that $\mathcal{B}$ ues colors blue and green.  Avoiding a monochromatic $K_3$ forces the edges in the blocks to all be red, and the subgraphs of $\mathcal{B}$ in blue and green to both be isomorphic to $C_5$.  Without loss of generality, assume that the vertex sets for the blocks are given by $U$, $W$, $X$, $Y$, and $Z$, with $|U|=1$ and $|W|=|X|=|Y|=|Z|=2$.  There must exist three $2$-element blocks whose vertices in $\mathcal{B}$ form a blue $P_3$.  Without loss of generality, suppose that the edges joining $X$ to $Y$ and $X$ to $Z$ are all blue, and that $X=\{x,y\}$.  Then the $K_{1,5}$-subgraph with center $x$ and leaves in $\{y\}\cup Y\cup Z$ is red/blue.

In all three subcases, we find that there exists a monochromatic $K_3$, a red/blue $K_{1,5}$, or a red/green $K_{1,6}$.  It follows that $$gr^3_{1,2}(K_3, K_3, K_34, K_{1,5}, K_{1,6}, K_{1,k})\le 9.$$ 

\underline{Case 6:}  Assume that $j=7$ and $k=7 $.  The Gallai $3$-coloring of $K_8$ given in Figure \ref{fig4jkcase4} avoids a monochromatic $K_3$, a red/blue $K_{1,5}$, a red/green $K_{1,7}$, and a blue/green $K_{1,7}$. It follows that $$gr^3_2(K_3, K_3, K_3, K_{1,5}, K_{1,7}, K_{1,7})\ge 9.$$  To prove the reverse inequality, consider a Gallai $3$-coloring of $K_9$, with base graph $\mathcal{B}$, chosen to have minimal order.  If a monochromatic $K_3$ is avoided, then Theorem \ref{Gallaistruct}, Lemma \ref{not3}, and $r(K_3, K_3)=6$ \cite{GG} imply that $|V(\mathcal{B})|\in \{2,4,5\}$, leading to the following subcases.

\underline{Subcase 6.1:} Suppose that $|V(\mathcal{B})|=2$ and denote the vertex sets for the blocks by $X$ and $Y$.  Without loss of generality, suppose that $|X|\ge |Y|$.   If a monochromatic $K_3$ is avoided, then by Lemma \ref{not5inB2}, neither block can have order $6$.  So, assume that $|X|=5$ and $|Y|=4$.  The subgraph induced by $Y$ cannot have any edges in the same color as the edge in $\mathcal{B}$ and there must exist at least two adjacent edges in this subgraph that are the same color.  Without loss of generality, suppose that $xy$ and $xz$ are the same color, where $x,y,z\in Y$. Then the $K_{1,7}$-subgraph with center $x$ and leaves in $\{y,z\}\cup X$ uses at most two colors.

\underline{Subcase 6.2:}  Suppose that $|V(\mathcal{B})|=4$.  By the pigeonhole principle, some block contains at least three vertices.  By Lemma \ref{not3inblock4/5} such a block contains a monochromatic $K_3$.

\underline{Subcase 6.3:}  Suppose that $|V(\mathcal{B})|=5$.  If a monochromatic $K_3$ is avoided, then Lemma \ref{not3inblock4/5} implies that one block has order $1$ and four blocks have order $2$.  The $K_{1,8}$-subgraph with center vertex corresponding with the block of order $1$ and the other eight vertices as leaves uses at most two colors. 

In all three subcases, we find that there exists a monochromatic $K_3$, a red/blue $K_{1,5}$, or a red/green $K_{1,6}$.  It follows that $$gr^3_{1,2}(K_3, K_3, K_34, K_{1,5}, K_{1,7}, K_{1,7})\le 9.$$

\underline{Case 7:}  Assume that $j=7$ and $k \ge 8 $.  The Gallai $3$-coloring of $K_9$ given in Figure \ref{fig4jkcase5} avoids a monochromatic $K_3$, a red/blue $K_{1,5}$, a red/green $K_{1,7}$, and a blue/green $K_{1,8}$. 
\begin{figure}[h!]
\centering
\begin{subfigure}{.4\textwidth}
    \centering
    \includegraphics[width=1\linewidth]{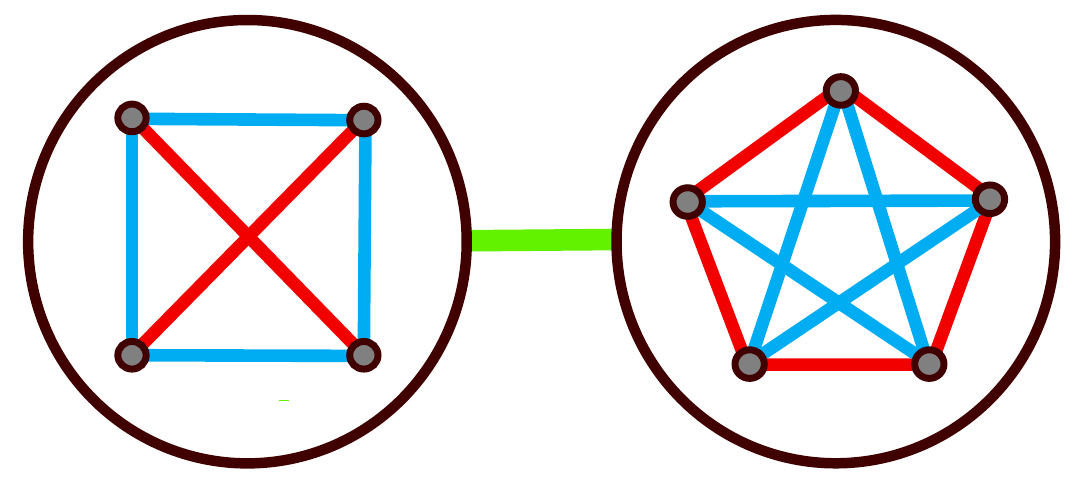} %Figure to be determined 
    \caption{}
    \label{fig4jkcase5}
\end{subfigure}\qquad
\begin{subfigure}{.4\textwidth}
    \centering
    \includegraphics[width=1\linewidth]{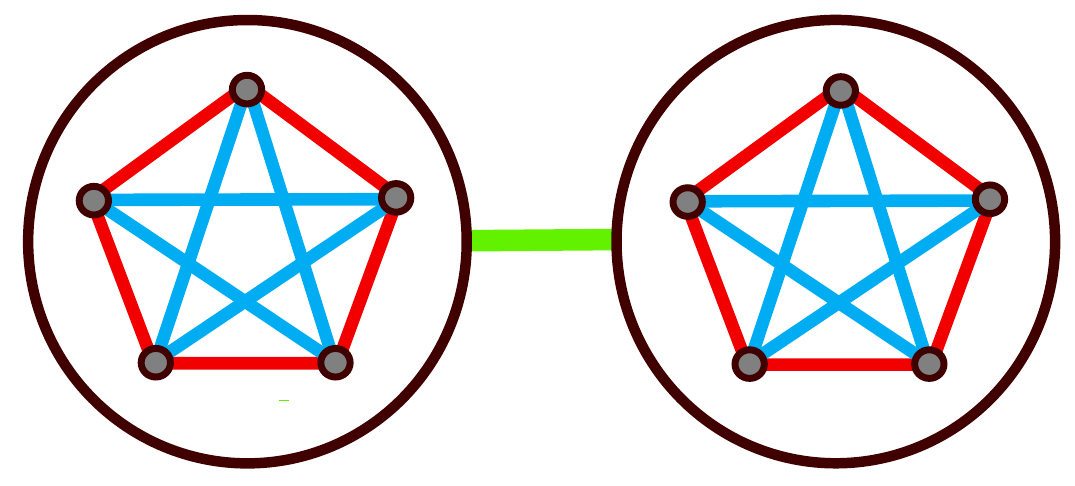} %Figure to be determined 
    \caption{}
    \label{fig4jkcase6}
\end{subfigure}
\caption{Some critical colorings corresponding to $gr^3_{1,2}(K_3, K_3, K_3, K_{1,5}, K_{1,j}, K_{1,k})$.}\label{fig4jkv2}
\end{figure}
It follows that $$gr^3_2(K_3, K_3, K_3, K_{1,5}, K_{1,7}, K_{1,8})\ge 10.$$ To prove the reverse inequality when $k \ge 8$, consider a Gallai $3$-coloring of $K_{10}$, with base graph $\mathcal{B}$, chosen to have minimal order.  If a monochromatic $K_3$ is avoided, then Theorem \ref{Gallaistruct}, Lemma \ref{not3}, and $r(K_3, K_3)=6$ \cite{GG} imply that $|V(\mathcal{B})|\in \{2,4,5\}$, leading to the following subcases.

\underline{Subcase 7.1:} Suppose that $|V(\mathcal{B})|=2$ and denote the vertex sets for the blocks by $X$ and $Y$.  If a monochromatic $K_3$ is avoided, then by Lemma \ref{not5inB2}, neither block can have order $6$.  So, assume that $|X|=5=|Y|$.  Neither block can contain an edge that is the same color as the edge in $\mathcal{B}$ and the subgraphs of the blocks in each of the other two colors are isomorphic to $C_5$.  If the edge in $\mathcal{B}$ is red, one can select two adjacent blue edges $xy$ and $xz$ in the subgraph induced by $X$.  Then the $K_{1,7}$-subgraph with center $x$ and leaves in $\{y,z\}\cup Y$ is red/blue.  
If the edge in $\mathcal{B}$ is blue or green, one can select two adjacent red edges $ab$ and $ac$ in the subgraph induced by $X$.  Then the $K_{1,7}$-subgraph with center $a$ and leaves in $\{b,c\}\cup Y$ is red/blue or red/green.   

\underline{Subcase 7.2:}  Suppose that $|V(\mathcal{B})|=4$.  By the pigeonhole principle, some block contains at least three vertices.  By Lemma \ref{not3inblock4/5} such a block contains a monochromatic $K_3$.

\underline{Subcase 7.3:}  Suppose that $|V(\mathcal{B})|=5$.  If a monochromatic $K_3$ is avoided, then Lemma \ref{not3inblock4/5} implies that every block has order $2$.  The $K_{1,8}$-subgraph with center vertex coming from some block and the other eight vertices coming from different blocks uses at most two colors.  If the $K_{1,8}$ is red/blue or red/green, then we are done, so assume that the edges in $\mathcal{B}$ are blue and green and that each block is a red $K_2$.  Denote the vertex sets for the blocks by $U$, $W$, $X$, $Y$, and $Z$ and suppose that the edges joining $X$ to $Y$ and the edges joining $X$ to $Z$ are all blue.  If $x,y\in X$, then the $K_{1,5}$-subgraph with center $x$ and leaves in $\{y\}\cup Y\cup Z$ is red and blue.

In all three subcases, we have shown that there is a monochromatic $K_3$, a red/blue $K_{1,5}$, or a red/green $K_{1,7}$.  It follows that $$gr^3_2(K_3, K_3, K_3, K_{1,5}, K_{1,7}, K_{1,k})\le 10.$$

\underline{Case 8:}  Assume that $j\ge 8$ and $k \ge 8$.  The Gallai $3$-coloring of $K_{10}$ given in Figure \ref{fig4jkcase6} avoids a monochromatic $K_3$, a red/blue $K_{1,5}$, a red/green $K_{1,8}$, and a blue/green $K_{1,8}$. It follows that $$gr^3_2(K_3, K_3, K_3, K_{1,5}, K_{1,8}, K_{1,8})\ge 11.$$ The inequality, $$gr^3_{1,2}(K_3, K_3, K_3, K_{1,5}, K_{1,j}, K_{1,k})\le 11$$ follows from Inequality (\ref{genupper}).
\end{proof}

\begin{theorem}
If $6\le j\le k$, then 
$$gr^3_{1,2}(K_3, K_3, K_3, K_{1,6}, K_{1,j}, K_{1,k})=\begin{cases} 7 & \mbox{if $j=6=k$} \\ 
9 & \mbox{if } \begin{cases} \mbox{$j=6$ and $k\in \{7,8\}$ or} \\ \mbox{$j=7=k$} \end{cases} \\
10 & \mbox{if $j=7$ and $k=8$} \\
11 & \mbox{if } \begin{cases} \mbox{$j\ge 6$ and $k\ge 9$ or} \\ %\mbox{$j\ge7$ and $k\ge9$ or} \\  
\mbox{$j=8=k$.} \end{cases} \end{cases} $$
\end{theorem}

\begin{proof} Consider the following cases.

\underline{Case 1:}  Assume that $j=6$ and $k=6 $.  The Gallai $3$-coloring of $K_6$ given in Figure \ref{fig4jkcase3} avoids a monochromatic $K_3$ and a $K_{1,6}$whose edges use at most two colors. It follows that $$gr^3_2(K_3, K_3, K_3, K_{1,6}, K_{1,6}, K_{1,6})\ge 7.$$ To prove the reverse inequality, consider a Gallai $3$-coloring of $K_7$, with base graph $\mathcal{B}$ chosen to have minimal order.   If a monochromatic $K_3$ is avoided, then Theorem \ref{Gallaistruct}, Lemma \ref{not3}, and $r(K_3, K_3)=6$ \cite{GG} imply that $|V(\mathcal{B})|\in \{2,4,5\}$.
If $|V(\mathcal{B})|\in \{4,5\}$, then one block contains a single vertex, and that vertex forms the center vertex for a $K_{1,6}$ whose edges use at most two colors.
So, assume that $|V(\mathcal{B})|=2$.   Without loss of generality, denote by $X$ and $Y$ the vertex sets for the blocks, with $|X|\ge |Y|$.  By Lemma \ref{not5inB2}, neither block can have order $6$.  If $|X|=5$ and $x,y\in Y$, then the $K_{1,6}$-subgraph with center $x$ and leaves in $\{y\}\cup X$ uses at most two colors.  If $|X|=4$ and $|Y|=3$, then two of the edges in the subgraph induced by $Y$ must be the same color.  Without loss of generality, assume that $xy$ and $xz$ are the same color, where $x,y,z\in Y$.  Then the $K_{1,6|}$-subgraph with center $x$ and leaves in $\{y,z\}\cup X$ uses at most two colors.

\underline{Case 2:}  Assume that $j=6$ and $k\in \{7,8\}$. The Gallai $3$-coloring of $K_8$ given in Figure \ref{fig4jkcase4} avoids a monochromatic $K_3$, a red/blue $K_{1,6}$, a red/green $K_{1,6}$, and a blue/green $K_{1,7}$. It follows that $$gr^3_2(K_3, K_3, K_3, K_{1,6}, K_{1,6}, K_{1,7})\ge 9.$$  To prove the reverse inequality when $j=6$ and $k=8$, consider a Gallai $3$-coloring of $K_9$, with base graph $\mathcal{B}$ chosen to have minimal order.  If a monochromatic $K_3$ is avoided, then Theorem \ref{Gallaistruct}, Lemma \ref{not3}, and $r(K_3, K_3)=6$ \cite{GG} imply that $|V(\mathcal{B})|\in \{2,4,5\}$, leading to the following subcases.

\underline{Subcase 2.1:} Suppose that $|V(\mathcal{B})|=2$ and denote the vertex sets for the blocks by $X$ and $Y$.  Without loss of generality, suppose that $|X|\ge |Y|$.   If a monochromatic $K_3$ is avoided, then by Lemma \ref{not5inB2}, neither block can have order $6$.  So, assume that $|X|=5$ and $|Y|=4$.  The subgraph induced by $Y$ cannot have any edges in the same color as the edge in $\mathcal{B}$ and there must exist at least two adjacent edges in this subgraph that are the same color.  Without loss of generality, suppose that $xy$ and $xz$ are the same color, where $x,y,z\in Y$. Then the $K_{1,7}$-subgraph with center $x$ and leaves in $\{y,z\}\cup X$ uses at most two colors.  If those two colors are red/blue or red/gren, then we are done, so assume that they are blue/green.  Since a monochromatic $K_3$ is avoided, there must exist two adjacent red edges $ab$ and $ac$ in the subgraph induced by $X$.  The $K_{1,6}$ subgraph with center $a$ and leaves in $\{b,c\}\cup Y$ is either red/blue or red/green.

\underline{Subcase 2.2:}  Suppose that $|V(\mathcal{B})|=4$.  By the pigeonhole principle, some block contains at least three vertices.  By Lemma \ref{not3inblock4/5} such a block contains a monochromatic $K_3$.

\underline{Subcase 2.3:} Suppose that $|V(\mathcal{B})|=5$.  If a monochromatic $K_3$ is avoided, then Lemma \ref{not3inblock4/5} implies that one block has order $1$ and the other blocks all have order $2$.  Then the $K_{1,8}$-subgraph with center vertex in the block of order $1$ and leaves given by the other eight vertices uses only two colors.

In all three subcases, we find that there is a monochromatic $K_3$, a red/blue $K_{1,6}$, a red/green $K_{1,6}$, or a blue/green $K_{1,8}$.  It follows that $$gr^3_{1,2}(K_3, K_3, K_3, K_{1,6}, K_{1,6}, K_{1,8})\le 9.$$

\underline{Case 3:}  Assume that $j=7=k$.  The Gallai $3$-coloring of $K_8$ given in Figure \ref{fig4jkcase5} avoids a monochromatic $K_3$, a red/blue $K_{1,6}$, a red/green $K_{1,7}$, and a blue/green $K_{1,7}$. It follows that $$gr^3_2(K_3, K_3, K_3, K_{1,6}, K_{1,7}, K_{1,7})\ge 9.$$ To prove the reverse inequality, consider a Gallai $3$-coloring of $K_9$, with base graph $\mathcal{B}$ chosen to have minimal order.  If a monochromatic $K_3$ is avoided, then Theorem \ref{Gallaistruct}, Lemma \ref{not3}, and $r(K_3, K_3)=6$ \cite{GG} imply that $|V(\mathcal{B})|\in \{2,4,5\}$, leading to the following subcases.

\underline{Subcase 3.1:} Suppose that $|V(\mathcal{B})|=2$ and denote the vertex sets for the blocks by $X$ and $Y$.  Without loss of generality, suppose that $|X|\ge |Y|$.   If a monochromatic $K_3$ is avoided, then by Lemma \ref{not5inB2}, neither block can have order $6$.  So, assume that $|X|=5$ and $|Y|=4$.  The subgraph induced by $Y$ cannot have any edges in the same color as the edge in $\mathcal{B}$ and there must exist at least two adjacent edges in this subgraph that are the same color.  Without loss of generality, suppose that $xy$ and $xz$ are the same color, where $x,y,z\in Y$.  Then the $K_{1,7}$-subgraph with center $x$ and leaves in $\{y,z\}\cup X$ uses at most two colors.
 
\underline{Subcase 3.2:}  Suppose that $|V(\mathcal{B})|=4$.  By the pigeonhole principle, some block contains at least three vertices.  By Lemma \ref{not3inblock4/5} such a block contains a monochromatic $K_3$.

\underline{Subcase 3.3:} Suppose that $|V(\mathcal{B})|=5$.  If a monochromatic $K_3$ is avoided, then Lemma \ref{not3inblock4/5} implies that one block has order $1$ and the other blocks all have order $2$.  Then the $K_{1,8}$-subgraph with center vertex in the block of order $1$ and leaves given by the other eight vertices uses only two colors.

In all three subcases, we have shown that there exists a monochromatic $K_3$, a red/blue $K_{1,6}$, a red/gren $K_{1,7}$, or a blue/green $K_{1,7}$.  It follows that $$gr^3_{1,2} (K_3, K_3, K_3, K_{1,6}, K_{1,7}, K_{1,7})\le 9.$$

\underline{Case 4:}  Assume that $j=7$ and $k=8$.  The Gallai $3$-coloring of $K_9$ given in Figure \ref{fig4jkcase5} avoids a monochromatic $K_3$, a red/blue $K_{1,6}$, a red/green $K_{1,7}$, and a blue/green $K_{1,8}$. It follows that $$gr^3_2(K_3, K_3, K_3, K_{1,6}, K_{1,7}, K_{1,8})\ge 10.$$ To prove the reverse inequality, consider a Gallai $3$-coloring of $K_{10}$, with base grpah $\mathcal{B}$ chosen to have minimal order.  If a monochromatic $K_3$ is avoided, then Theorem \ref{Gallaistruct}, Lemma \ref{not3}, and $r(K_3, K_3)=6$ \cite{GG} imply that $|V(\mathcal{B})|\in \{2,4,5\}$, leading to the following subcases.

\underline{Subcase 4.1:}  Suppose that $|V(\mathcal{B})|=2$ and denote the vertex sets for the blocks by $X$ and $Y$.  If a monochromatic $K_3$ is avoided, then by Lemma \ref{not5inB2}, neither block can have order $6$.  So, assume that $|X|=5=|Y|$.  If a monochromatic $K_3$ is avoided, then edges in the subgraphs induced by $X$ and $Y$ must receive different colors from the color in $\mathcal{B}$ and the subgraphs in each of those colors form $C_5$-subgraphs.  If the edge in $\mathcal{B}$ is red, then there exist two adjacent edges $xy$ and $xz$ in the subgraph induced by $X$ that are blue.  Then the $K_{1,7}$-subgraph with center $x$ and leaves in $\{y,z\}\cup Y$ is red/blue.  If the edge in $\mathcal{B}$ is blue or green, then there exist two adjacent edges $ab$ and $ac$ in the subgraph induced by $Y$ that are red.  Then the $K_{1,7}$-subgraph with center $a$ and leaves in $\{b,c\}\cup Y$ is red/blue. 

\underline{Subcase 4.2:}  Suppose that $|V(\mathcal{B})|=4$.  By the pigeonhole principle, some block contains at least three vertices.  By Lemma \ref{not3inblock4/5} such a block contains a monochromatic $K_3$.

\underline{Subcase 4.3:} Suppose that $|V(\mathcal{B})|=5$.  If a monochromatic $K_3$ is avoided, then Lemma \ref{not3inblock4/5} implies that every block has order $2$.  Then the $K_{1,8}$-subgraph with center vertex coming from some block and the other eight vertices coming from different blocks uses at most two colors.  

In all three subgraphs, we find that there exists a monochromatic $K_3$, a red/blue $K_{1,6}$, a red/green $K_{1,7}$, or a blue/green $K_{1,8}$.  It follows that 
$$gr^3_2(K_3, K_3, K_3, K_{1,6}, K_{1,7}, K_{1,8})\le 10.$$

\underline{Case 5:}  Assume that $j\ge 6$ and $k\ge 9$.  The Gallai $3$-coloring of $K_{10}$ given in Figure \ref{figi=6} avoids a monochromatic $K_3$, a red/blue $K_{1,6}$, a red/green $K_{1,6}$, and a blue/green $K_{1,9}$. 
\begin{figure}
\centerline{\includegraphics[width=.3\textwidth]{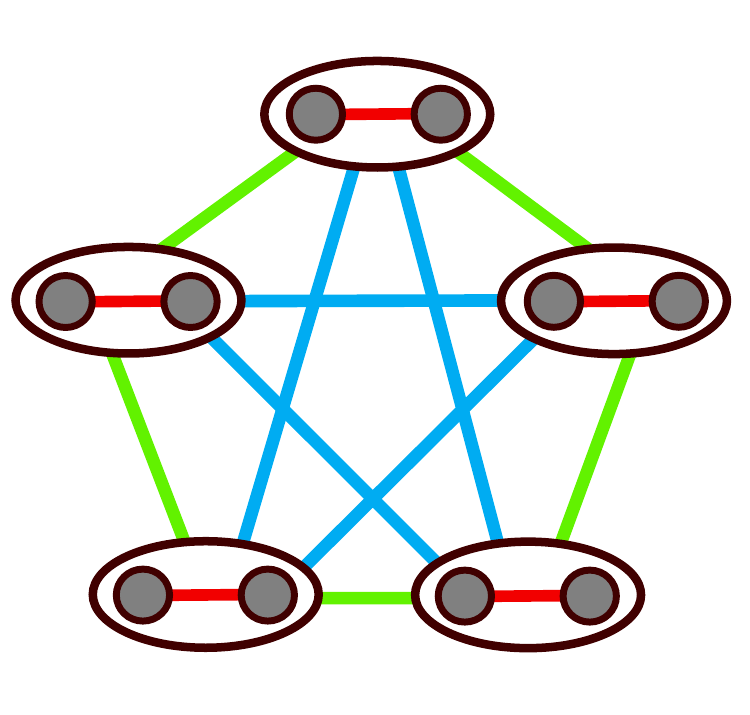}}\caption{A Gallai $3$-coloring of $K_{10}$ that avoids a monochromatic $K_3$, a red/blue $K_{1,6}$, a red/green $K_{1,6}$, and a blue/green $K_{1,9}$.}\label{figi=6}
\end{figure}  It follows that $$gr^3_2(K_3, K_3, K_3, K_{1,6}, K_{1,6}, K_{1,9})\ge 11.$$  The upper bound 
$$gr^3_2(K_3, K_3, K_3, K_{1,6}, K_{1,j}, K_{1,k})\le 11$$ follows from Inequality (\ref{genupper}).

\underline{Case 6:} Assume that $j=8=k$.  The Gallai $3$-coloring of $K_{10}$ given in Figure \ref{fig4jkcase6} avoids a monochromatic $K_3$, a red/blue $K_{1,6}$, a red/green $K_{1,8}$, and a blue/green $K_{1,8}$. It follows that $$gr^3_2(K_3, K_3, K_3, K_{1,6}, K_{1,8}, K_{1,8})\ge 11.$$  The upper bound 
$$gr^3_2(K_3, K_3, K_3, K_{1,6}, K_{1,8}, K_{1,8})\le 11$$ follows from Inequality (\ref{genupper}).
\end{proof}

\begin{theorem}
If $7\le j\le k$, then $$gr^3_{1,2}(K_3, K_3, K_3, K_{1,7}, K_{1,j}, K_{1,k})=
\begin{cases} 9 & \mbox{if $j=7=k$} \\ 
10 & \mbox{if $j=7$ and $k= 8$} \\
11 & \mbox{if }\begin{cases} \mbox{$j\ge 7$ and $k\ge9$ or} \\
\mbox{$j=8=k$.} \end{cases}\end{cases}$$
\end{theorem}

\begin{proof} Consider the following cases.

\underline{Case 1:} Assume that $j=7$ and $k=7$. The Gallai $3$-coloring of $K_8$ given in Figure \ref{fig4jkcase5} avoids a monochromatic $K_3$, a red/blue $K_{1,7}$, a red/green $K_{1,7}$, and a blue/green $K_{1,7}$. It follows that $$gr^3_{1,2}(K_3, K_3, K_3, K_{1,7}, K_{1,7}, K_{1,7})\ge 9.$$ To prove the reverse inequality, consider a Gallai $3$-coloring of $K_9$, with base graph $\mathcal{B}$ chosen to have minimal order.  If a monochromatic $K_3$ is avoided, then Theorem \ref{Gallaistruct}, Lemma \ref{not3}, and $r(K_3, K_3)=6$ \cite{GG} imply that $|V(\mathcal{B})|\in \{2,4,5\}$, leading to the following subcases.

\underline{Subcase 1.1:} Suppose that $|V(\mathcal{B})|=2$ and denote the vertex sets for the blocks by $X$ and $Y$.  Without loss of generality, suppose that $|X|\ge |Y|$.   If a monochromatic $K_3$ is avoided, then by Lemma \ref{not5inB2}, neither block can have order $6$.  So, assume that $|X|=5$ and $|Y|=4$.  The subgraph induced by $Y$ cannot have any edges in the same color as the edge in $\mathcal{B}$ and there must exist at least two adjacent edges in this subgraph that are the same color.  Without loss of generality, suppose that $xy$ and $xz$ are the same color, where $x,y,z\in Y$.  Then the $K_{1,7}$-subgraph with center $x$ and leaves in $\{y,z\}\cup X$ uses at most two colors.

\underline{Subcase 1.2:}  Suppose that $|V(\mathcal{B})|=4$.  By the pigeonhole principle, some block contains at least three vertices.  By Lemma \ref{not3inblock4/5} such a block contains a monochromatic $K_3$.

\underline{Subcase 1.3:} Suppose that $|V(\mathcal{B})|=5$.  If a monochromatic $K_3$ is avoided, then Lemma \ref{not3inblock4/5} implies that one block has order $1$ and the other blocks all have order $2$.  Then the $K_{1,8}$-subgraph with center vertex in the block of order $1$ and leaves given by the other eight vertices uses only two colors.

In all three subcases, we find that there exists a monochromatic $K_3$ or a $K_{1,7}$ whose edges use at most two colors.  It follows that $$gr^3_{1,2}(K_3, K_3, K_3, K_{1,7}, K_{1,7}, K_{1,7})\le 9.$$

\underline{Case 2:}  Assume that $j=7$ and $k=8$.  The Gallai $3$-coloring of $K_9$ given in Figure \ref{fig4jkcase4} avoids a monochromatic $K_3$, a red/blue $K_{1,6}$, a red/green $K_{1,7}$, and a blue/green $K_{1,8}$. It follows that $$gr^3_2(K_3, K_3, K_3, K_{1,7}, K_{1,7}, K_{1,8})\ge 10.$$ To prove the reverse inequality when $j=7$ and $k=8$, consider a Gallai $3$-coloring of $K_{10}$, with base graph $\mathcal{B}$ chosen to have minimal order.  If a monochromatic $K_3$ is avoided, then Theorem \ref{Gallaistruct}, Lemma \ref{not3}, and $r(K_3, K_3)=6$ \cite{GG} imply that $|V(\mathcal{B})|\in \{2,4,5\}$, leading to the following subcases.

\underline{Subcase 2.1:}  Suppose that $|V(\mathcal{B})|=2$ and denote the vertex sets for the blocks by $X$ and $Y$.  If a monochromatic $K_3$ is avoided, then by Lemma \ref{not5inB2}, neither block can have order $6$.  So, assume that $|X|=5=|Y|$.  If a monochromatic $K_3$ is avoided, then edges in the subgraphs induced by $X$ and $Y$ must receive different colors from the color in $\mathcal{B}$ and the subgraphs in each of those colors form $C_5$-subgraphs.  If the edge in $\mathcal{B}$ is red, then there exist two adjacent edges $xy$ and $xz$ in the subgraph induced by $X$ that are blue.  Then the $K_{1,7}$-subgraph with center $x$ and leaves in $\{y,z\}\cup Y$ is red/blue.  If the edge in $\mathcal{B}$ is blue or green, then there exist two adjacent edges $ab$ and $ac$ in the subgraph induced by $Y$ that are red.  Then the $K_{1,7}$-subgraph with center $a$ and leaves in $\{b,c\}\cup Y$ is red/blue. 

\underline{Subcase 2.2:}  Suppose that $|V(\mathcal{B})|=4$.  By the pigeonhole principle, some block contains at least three vertices.  By Lemma \ref{not3inblock4/5} such a block contains a monochromatic $K_3$.

\underline{Subcase 2.3:} Suppose that $|V(\mathcal{B})|=5$.  If a monochromatic $K_3$ is avoided, then Lemma \ref{not3inblock4/5} implies that every block has order $2$.  Then the $K_{1,8}$-subgraph with center vertex coming from some block and the other eight vertices coming from different blocks uses at most two colors.  

In all three subcases, we find that there exists a monochromatic $K_3$, a red/blue $K_{1,7}$, a red/green $K_{1,7}$, or a blue/green $K_{1,8}$.  It follows that $$gr^3_2(K_3, K_3, K_3, K_{1,7}, K_{1,7}, K_{1,8})\le 10.$$

\underline{Case 3:}  Assume that $j\ge 7$ and $k\ge 9$. The Gallai $3$-coloring of $K_{10}$ given in Figure \ref{figi=6} avoids a monochromatic $K_3$, a red/blue $K_{1,7}$, a red/green $K_{1,7}$, and a blue/green $K_{1,9}$. It follows that $$gr^3_2(K_3, K_3, K_3, K_{1,7}, K_{1,7}, K_{1,9})\ge 11.$$  The upper bound 
$$gr^3_2(K_3, K_3, K_3, K_{1,7}, K_{1,j}, K_{1,k})\le 11$$ follows from Inequality (\ref{genupper}).

\underline{Case 4:} Assume that  $j=8=k$.  The Gallai $3$-coloring of $K_{10}$ given in Figure \ref{fig4jkcase6} avoids a monochromatic $K_3$, a red/blue $K_{1,7}$, a red/green $K_{1,8}$, and a blue/green $K_{1,8}$. It follows that $$gr^3_2(K_3, K_3, K_3, K_{1,7}, K_{1,8}, K_{1,8})\ge 11.$$  The upper bound 
$$gr^3_2(K_3, K_3, K_3, K_{1,7}, K_{1,8}, K_{1,8})\le 11$$ follows from Inequality (\ref{genupper}).
\end{proof}

\begin{theorem}
If $8\le i\le j\le k$, then $$gr^3_{1,2}(K_3, K_3, K_3, K_{1,i}, K_{1,j}, K_{1,k})=11.$$
\end{theorem}

\begin{proof}
Assume that $i,j,k \ge 8$.  The Gallai $3$-coloring of $K_{10}$ given in Figure \ref{figi=6} avoids a monochromatic $K_3$, a red/blue $K_{1,8}$, a red/green $K_{1,8}$, and a blue/green $K_{1,8}$. 
It follows that  $$gr^3_2(K_3, K_3, K_3, K_{1,8}, K_{1,8}, K_{1,8})\ge 11.$$ The upper bound $$gr^3_2(K_3, K_3, K_3, K_{1,i}, K_{1,j}, K_{1,k})\le 11.$$follows from Inequality (\ref{genupper}).
\end{proof}

%%%%%%%%%%%%%%%%%%%%%%%%%%%%%%%%%%%%%%%%%%%%%%%%%%%%%
%% Conclusion
%%%%%%%%%%%%%%%%%%%%%%%%%%%%%%%%%%%%%%%%%%%%%%%%%%%%%
\section{Conclusion}\label{con}

Building off of the work of Liu and Chung \cite{LC}, a next step in the evaluation of chromatic Gallai-Ramsey numbers would be to focus on numbers of the form $$gr^3_{1,2}(K_3, K_3, K_3, K_i, K_j, K_k)$$ and $$gr^4_{1,3}(K_3, K_3, K_3, K_3, K_i, K_j, K_k, K_m).$$ (cf. Sections 2.2.2  and 2.2.4 of \cite{B2}).  One can also extend the work of Jacobson \cite{J2} in 1982 to evaluate $4$-color chromatic Gallai-Ramsey numbers of the form $$gr^4_{1,2}(K_3, K_3, K_3, K_3, K_i, K_j, K_k, K_m, K_n, K_p)$$ (cf. Section 2.2.3 of \cite{B2}).

%%%%%%%%%%%%%%%%%%%%%%%%%%%%%%%%%%%%%%%%%%%%%%%%%
% References
%%%%%%%%%%%%%%%%%%%%%%%%%%%%%%%%%%%%%%%%%%%%%%%%%
\bibliographystyle{amsplain}

%\subsection*{Acknowledgements}
%The third author is supported by the Senior Research Fellowship of University Grant Commission, New %Delhi, India.  
\bigskip

%\bibliographystyle{plain}
%\bibliography{ref}

\end{document}